\documentclass[11pt,a4paper,reqno]{amsart}
\usepackage[
    a4paper,
    left=3cm,
    right=3cm,
    top=2.8cm,
    bottom=3cm
]{geometry}

\usepackage{mathtools}
\usepackage{amssymb}
\usepackage{mathrsfs}

\usepackage{graphicx}
\usepackage{tikz}
\usepackage{tikz-cd}
\usetikzlibrary{decorations.pathmorphing,arrows.meta}

\usepackage{booktabs}
\usepackage{float}

\usepackage{microtype}
\usepackage[hidelinks]{hyperref}

\numberwithin{equation}{section}

\newcommand{\N}{\mathbb{N}}

\newcommand{\R}{\mathbb{R}}

\DeclareMathOperator{\grad}{grad}

\DeclareMathOperator{\supp}{supp}

\theoremstyle{plain}
\newtheorem{theorem}{Theorem}[section]
\newtheorem{lemma}[theorem]{Lemma}
\newtheorem{corollary}[theorem]{Corollary}
\newtheorem{proposition}[theorem]{Proposition}

\theoremstyle{definition}
\newtheorem{definition}[theorem]{Definition}
\newtheorem{example}[theorem]{Example}

\theoremstyle{remark}
\newtheorem{remark}[theorem]{Remark}

\newif\ifdraft
\drafttrue

\begin{document}

\title[Geodesic Confinement and Variational Limits of Penalty Metrics]
{Geodesic Confinement and Variational Limits of Riemannian Penalty Metrics}

\author{Jacob R. Goodman}

\address{Department of Mathematical Sciences,
Norwegian University of Science and Technology (NTNU),
Trondheim, Norway}

\email{jacob.goodman@ntnu.no}



\date{}

\thanks{This work was supported by the Marie Skłodowska-Curie grant agreement No. 101206748 (GNACS)}

\begin{abstract}
    We introduce geodesic confinement, a natural generalization of geodesic convexity, and investigate its realization through exact rank-one updates $g_f=g+df\otimes df$ of a fixed, complete Riemannian metric $g$, where $f$ is a scalar field encoding the penalty. For arbitrary closed forbidden regions, we derive quantitative sufficient conditions on the penalty functions ensuring that every length-minimizing geodesic connecting prescribed boundary data avoids the forbidden region. We establish the existence of such smooth, complete metrics whenever the avoidance problem is feasible, and extend these guarantees to families of boundary conditions. We then investigate the asymptotic approximation of state-constrained variational problems through families of penalty metrics. We establish $\Gamma$-convergence of the associated energy functionals to the relaxation of the constrained energy, together with convergence of optimal values and subsequential convergence of minimizing geodesics. We characterize strong $H^1$ convergence in terms of the topology of the admissible path space, providing sufficient geometric conditions and counterexamples. Finally, we show that arbitrarily small modifications of the forbidden region can restore strong convergence of minimizing trajectories while approximating the original optimal value, and characterize when the corresponding variational limits coincide.
\end{abstract}

\maketitle

\section{Introduction}
Classical Riemannian geometry and its applications concerns itself with studying the geometric and analytic properties of Riemannian manifolds, viewed as a pair $(M, g)$, where $M$ is a smooth manifold and $g$ is a Riemannian metric. While the underlying smooth manifold is typically prescribed by the particular application, there is often considerable freedom in the choice of metric. For instance, many methods in Riemannian optimization and Riemannian numerical integration depend intimately on the underlying Riemannian structure, despite not being canonically defined by the algorithm itself. Recent work has exploited this freedom to improve the conditioning of a problem, giving rise to the interpretation of metric design as a \emph{preconditioning strategy} \cite{Mishra2016}. Contrastingly, in geometric mechanics, the metric is generally prescribed by the kinetic energy of the system. Nevertheless, suitable metric deformations may provide useful approximations of the original dynamics, or may be realized exactly through the introduction of control inputs, as in the method of controlled Lagrangians \cite{ControlledLagrangians2000}, or the recent work on Riemannian preconditioning in trajectory-tracking \cite{GoodmanJasa}.

These considerations motivate a somewhat different perspective on the study of Riemannian manifolds. Rather than working with a single Riemannian metric $g$, one may consider a distinguished class of metrics constructed with respect to $g$, and seek to understand the extent to which desirable geometric properties can be realized within this class. In this paper, we consider exact positive semi-definite rank-one updates of the form
\begin{equation}\label{eq:penalty_metric}
    g_f := g + df\otimes df,
\end{equation}
where $f$ is a smooth scalar field on $M$. Such modifications arise naturally in the study of completeness of Riemannian manifolds \cite{Gordon1973}, and represent minimal deformations of the metric $g$ in the algebraic sense that the difference between the original and modified metric tensors has the smallest possible nonzero rank. Since $g_f$ enlarges the original metric by penalizing motion in directions along which $f$ varies, we refer to such metrics as \emph{penalty metrics}.

The geometric properties of interest in this paper are related to the classical notion of geodesic convexity. Given a Riemannian manifold $(M,g)$, classical approaches to the study of geodesically convex subsets frequently relate their convexity to the regularity of their boundaries \cite{Bishop1974,Bartolo2002}. We consider a complementary problem: given a closed subset $S\subset M$ and a set $B\subseteq M\setminus S$, to what extent can one ensure that every minimizing geodesic connecting points of $B$ remains in $M\setminus S$ through a suitable choice of penalty metric? By allowing the set of admissible boundary conditions to differ from the region in which geodesics are required to remain, we obtain a generalization of geodesic convexity, which we refer to as \emph{geodesic confinement}. In this paper, we are interested in both the exact realization of such confinement properties and the asymptotic recovery of the intrinsic length geometry of $M\setminus S$.

The problem of exact realization is closely related to the treatment of state constraints in optimization and control theory through barrier functions and artificial potentials \cite{Nocedal2006,Rimon1992,Bloch2021,Goodman2022}. Alternatively, constraints may be encoded directly into the geometry of the admissible region by constructing singular metrics which place its boundary at infinite distance, as has recently been explored in the control of constrained mechanical systems \cite{Acosta2026}. Metric modifications have also been studied in the context of generating region-avoiding geodesics \cite{Klein2023}. Here, we seek to obtain confinement properties through smooth, finite metric modifications defined on the entirety of $M$. The forbidden region thus remains accessible, and confinement is achieved through the length-minimizing properties of geodesics rather than through the completeness of the restricted geometry.

The realization of confinement properties does not in itself guarantee that the resulting geodesics approximate length-minimizing curves in $M\setminus S$ with respect to the original Riemannian metric $g$. As such, the second objective of this paper is to study the asymptotic recovery of the intrinsic length geometry of $M\setminus S$ through families of penalty metrics. This requires balancing the increasingly severe penalization of trajectories intersecting approaching $S$ with the preservation of the original geometry away from the forbidden region. To that end, we introduce \emph{uniform avoidance families} of smooth penalty functions, whose gradients vanish asymptotically away from $S$ while their values develop increasingly large separations across the forbidden region. 

The remainder of this paper is organized as follows. In Section~2, we collect preliminary geometric and analytic properties of penalty metrics, including elementary estimates and classical completeness results. In Section~3, we address the exact realization of geodesic confinement properties. We derive quantitative sufficient conditions on penalty functions which guarantee that every minimizing geodesic connecting prescribed boundary data avoids a given closed subset $S\subset M$. In particular, we show that whenever the boundary data can be connected by a curve avoiding $S$, there exists a smooth penalty metric on $M$ for which every minimizing geodesic connecting these data avoids $S$, without imposing any regularity assumptions on the forbidden region. We subsequently establish conditions under which a single penalty metric realizes confinement uniformly over entire families of boundary conditions. These results reveal a relationship between the realization of geodesic confinement properties and the topology of the underlying manifold. In particular, we show that on complete, noncompact manifolds which are connected at infinity, any compact forbidden region can be avoided by all minimizing geodesics whose endpoints lie sufficiently far from the region, through a suitable choice of penalty metric.

In Section~4, we address the asymptotic recovery of the intrinsic length geometry of $M\setminus S$ using the formalism of $\Gamma$-convergence \cite{DalMaso1993,Braides2002}. We establish conditions under which the energy functionals associated with families of penalty metrics $\Gamma$-converge to the relaxation of the energy functional of $g$ restricted to the space of avoiding curves. In particular, the intrinsic length distances on $M\setminus S$ are recovered as pointwise limits of Riemannian distances on $M$ induced by smooth, complete metrics. We establish convergence of the optimal energies and the uniform and weak $H^1$ subsequential convergence of sequences of minimizing geodesics. We further provide necessary and sufficient conditions under which convergence can be upgraded to the strong $H^1$ topology, which reveals that the variational limit is governed by the topology of the space of curves avoiding the forbidden region. We establish geometric regularity conditions on $S$ which guarantee strong convergence of minimizing geodesics, and provide examples demonstrating that these conditions are not necessary. Finally, we show that the variational limit of penalty metrics coincides with that obtained through metric inflations of the forbidden region, whereas metric erosions describe a related, but distinct limiting problem. Finally, we show that these two limiting problems coincide precisely when the previously identified topological conditions on the admissible path space hold. Hence, we establish a relationship between the geometry of the forbidden region, the topology of the admissible path spaces, and the variational limits of their geometric approximations.

\section{Penalty Metrics}\label{sec: Gordonian}

Unless otherwise stated, all Riemannian manifolds considered throughout this paper are assumed to be smooth and connected Let $(M,g)$ be a Riemannian manifold and $f\in C^\infty(M)$. We remark that the smoothness of both the Riemannian manifold and the scalar fields used to construct penalty metrics can be relaxed significantly in many places, though such an analysis goes beyond the scope of the paper. Following the terminology introduced in Section~1, we refer to the metric
$$
    g_f:=g+df\otimes df
$$
as the \emph{penalty metric} associated to $f$. Since $df\otimes df$ is a positive semi-definite symmetric $(0,2)$-tensor field, $g_f$ is again a Riemannian metric and satisfies $\|v\|_g\leq\|v\|_{g_f}$ for all $v\in TM$. Consequently, the length of any absolutely continuous curve can only increase under the modification, and the corresponding Riemannian distance functions satisfy
$$
    d_g(x,y)\leq d_{g_f}(x,y)
$$
for all $x,y\in M$.

Metric modifications of this form were considered by Gordon \cite{Gordon1973}, who showed that $g_f$ is complete whenever $f$ is proper, even if the original metric $g$ is incomplete. This construction has subsequently been exploited in the study of spaces of admissible geometric configurations \cite{Herzog2023} and in the control of mechanical systems subject to configuration constraints \cite{Acosta2026}. In this paper, we are primarily interested in modifications of metrics which are already complete, in which case no additional assumptions on $f$ are needed to ensure completeness of $g_f$. We first record this property in a slightly more general setting (see also \cite{Gordon1973}).

\begin{lemma}\label{lemma: penalty_completeness}
    Let $(M,g)$ be a complete Riemannian manifold and let $\bar{g}$ be a smooth, positive semi-definite symmetric $(0,2)$-tensor field on $M$. Then $g+\bar{g}$ is a complete Riemannian metric on $M$.
\end{lemma}

\begin{proof}
    Since
    $$
        \|v\|_{g+\bar{g}}^2
        =\|v\|_g^2+\bar{g}(v,v)>0
    $$
    for every nonzero $v\in TM$, the tensor $g+\bar{g}$ defines a Riemannian metric. Moreover, $d_g\leq d_{g+\bar{g}}$. Hence, if $(q_n)$ is Cauchy with respect to $d_{g+\bar{g}}$, then it is also Cauchy with respect to $d_g$. By completeness of $g$, there exists some $q\in M$ such that $q_n\to q$ with respect to $d_g$. Since both Riemannian distance functions induce the manifold topology, we also have $q_n\to q$ with respect to $d_{g+\bar{g}}$. Hence, $g+\bar{g}$ is complete.
\end{proof}

In particular, if $(M,g)$ is complete, then every smooth penalty metric $g_f$ is complete. By the Hopf--Rinow theorem, any two points of $M$ can therefore be connected by a $g_f$-length minimizing geodesic. The geometric significance of restricting our attention to metric modifications generated by exact one-forms is made apparent by the following classical observation \cite{Gordon1973}.

\begin{lemma}\label{lemma: isometry graph}
    Suppose that $(M,g)$ is a Riemannian manifold, $f\in C^\infty(M)$, and
    $$
        G(f):=\{(q,f(q))\mid q\in M\}
    $$
    is the graph of $f$. Let $g^\ast$ denote the Riemannian metric on $G(f)$ induced by its inclusion into $(M\times\R,g\oplus g_{\mathrm{Euc}})$. Then $(M,g_f)$ and $(G(f),g^\ast)$ are isometric as Riemannian manifolds.
\end{lemma}

\begin{proof}
    The map $\iota_f:M\to G(f)$ defined by $\iota_f(q):=(q,f(q))$ is a diffeomorphism. Moreover, for any $v,w\in T_qM$, we have
    \begin{align*}
        (\iota_f^\ast g^\ast)_q(v,w)
        &=g_q(v,w)+df_q(v)df_q(w) =(g_f)_q(v,w).
    \end{align*}
    Hence, $\iota_f$ is an isometry.
\end{proof}

The graph interpretation of penalty metrics provides an intuitive anchor upon which we will base our subsequent designs. In particular, if the penalty function $f$ varies significantly over a fixed region $S \subset M$, then curves traveling through $S$ will experience large length penalties relative to the original Riemannian metric $g$. If additionally $f$ is sufficiently flat away from $S$, length-minimizing curves with respect to $g_f$ will be incentivized to avoid $S$. We make this rigorous in the next section. First, we relate the modified Riemannian distance function of penalty metrics directly to the values of the penalty function, without requiring estimates on its derivatives.

\begin{corollary}\label{cor: penalty_distance_bound}
    Let $g_f=g+df\otimes df$. Then, for all $x,y\in M$,
    $$d_{g_f}(x,y)^2 \geq d_g(x,y)^2+|f(x)-f(y)|^2.$$
\end{corollary}

\begin{proof}
    By Lemma~\ref{lemma: isometry graph}, $d_{g_f}(x,y)$ is equal to the intrinsic distance in $G(f)$ between $(x,f(x))$ and $(y,f(y))$. Since the intrinsic distance in $G(f)$ is bounded below by the ambient distance in the product manifold $(M\times\R,g\oplus g_{\mathrm{Euc}})$, the result follows immediately.
\end{proof}

Before proceeding, we consider the limiting case in which a penalty function becomes unbounded near the boundary of a prescribed region. Such constructions, which we refer to as \emph{barrier metrics}, provide a means of rendering the restriction of a Riemannian metric to an open subset complete \cite{Gordon1973,Acosta2026}.

\begin{lemma}\label{lemma: barrier_functions}
    Suppose that $(M,g)$ is a complete Riemannian manifold. Let $S\subset M$ be closed, define $N:=M\setminus S$, and suppose that $f\in C^\infty(N)$ satisfies $|f(q)|\to\infty$ as $q\to\partial S$ through $N$. Then $g_f=g+df\otimes df$ is a complete Riemannian metric on each connected component of $N$.
\end{lemma}

\begin{proof}
    Consider the graph
    $$
        G(f)=\{(q,f(q))\mid q\in N\}\subset M\times\R.
    $$
    We first show that $G(f)$ is closed in $M\times\R$. Suppose that a sequence $(q_n,f(q_n))$ in $G(f)$ converges to some $(q^\ast,w^\ast)\in M\times\R$. If $q^\ast\in N$, then continuity gives $f(q_n)\to f(q^\ast)=w^\ast$, so that $(q^\ast,w^\ast)\in G(f)$. Otherwise, since $q_n\in N$ for every $n\in\N$, we must have $q^\ast\in\partial S$. By assumption, $|f(q_n)|\to\infty$, contradicting the convergence of $f(q_n)$ to the finite value $w^\ast$. Hence, $G(f)$ is closed.

    Since $(M,g)$ is complete, the product manifold $(M\times\R,g\oplus g_{\mathrm{Euc}})$ is complete. Therefore, each connected component of the closed embedded submanifold $G(f)$ is complete with respect to its induced Riemannian metric $g^\ast$. The result follows from Lemma~\ref{lemma: isometry graph}, since $(N,g_f)$ is isometric to $(G(f),g^\ast)$.
\end{proof}

The completeness of barrier metrics ensures that their geodesics cannot reach the forbidden region in finite time, and hence it is guaranteed by Hopf--Rinow that length-minimizing geodesics connecting two points in $M \setminus S$ exist and avoid the forbidden region $S$. In contrast, the penalty metrics considered in the remainder of this paper are smooth on the entirety of $M$, so that the forbidden region remains at finite Riemannian distance. Our objective is to establish the extent to which the confinement properties of barrier metrics can nevertheless be reproduced by such globally defined metrics, provided that we restrict our attention to minimizing geodesics connecting prescribed boundary data. We address this problem in Section~\ref{sec: obs_avoid_geo}.

\section{Sufficient Conditions for Obstacle Avoidance}
\label{sec: obs_avoid_geo}

Let $(M,g)$ be a complete Riemannian manifold. Fix $T>0$ and boundary conditions $q_0,q_T\in M$. We define the admissible path space
$$
X_{q_0,q_T}
:=
\{q\in H^1([0,T],M)
\ \vert\
q(0)=q_0,\ q(T)=q_T\}.
$$
We will frequently drop the subscripts when the boundary conditions are clear from context, or are otherwise unimportant to the discussion.
Unless otherwise stated, we equip $X$ with the strong $H^1$ topology. See Appendix \ref{app: Sobolev_paths} for additional background on the formalism adopted here in treating Sobolev spaces modeled on Riemannian manifolds, or \cite{Hebey} for a more complete reference.

Let $S\subset M$ be a non-empty, closed subset representing a forbidden region. We denote the Riemannian distance from a point $x\in M$ to $S$ by
$$
d_g(x,S):=\inf_{y\in S}d_g(x,y).
$$
We assign to every continuous curve $q:[0,T]\to M$ the \emph{clearance} defined by
$$c_S[q]:=\min_{t\in[0,T]}d_g(q(t),S).$$
In particular, $c_S[q] > 0$ if and only if $q([0,T]) \cap S = \emptyset$, at which point $q$ is said to \emph{avoid} $S$. 
The \emph{avoidance domain} associated with $S$ and the prescribed boundary conditions is therefore defined by
$$
\Omega
:=
\{q\in X\ \vert\ c_S[q]>0\}.
$$

Since the Sobolev embedding $H^1([0,T],M)\hookrightarrow C^0([0,T],M)$ is continuous, strong $H^1$ convergence implies uniform convergence. Moreover, since $x\mapsto d_g(x,S)$ is $1$-Lipschitz, the clearance functional satisfies
$$
|c_S[q_1]-c_S[q_2]|
\le
\max_{t\in[0,T]}d_g(q_1(t),q_2(t))
$$
for any two continuous curves $q_1,q_2$. Consequently, $c_S$ is continuous with respect to the strong $H^1$ topology on $X$, and hence $\Omega$ is open in $X$. Unless otherwise stated, we equip $\Omega$ with the induced subspace topology.

There are two major objectives of this paper:
\begin{enumerate}
    \item[\textbf{OB1:}]
    For a given closed forbidden region $S\subset M$ and collection of boundary conditions $\mathcal B\subset M$, determine sufficient conditions on the penalty $f\in C^\infty(M)$ such that every length-minimizing geodesic of
    $g_f:=g+df\otimes df$
    connecting boundary conditions in $\mathcal B$ avoids $S$.

    \item[\textbf{OB2:}]
    For a given closed forbidden region $S$, study the asymptotic behavior of sequences of length-minimizing geodesics associated with families of penalty metrics
    $g_\tau:=g+df_\tau\otimes df_\tau$,
    where $(f_\tau)_{\tau\in\mathcal I}$ is a family of smooth scalar fields indexed by a directed set $\mathcal I$. In particular, we seek conditions under which these metrics approximate the constrained optimization problem
    \begin{equation}\label{eq: optimal control problem}
        \inf_{q\in\Omega}E_g[q],
    \end{equation}
    where $E_g$ denotes the \emph{energy functional} of the Riemannian metric $g$, and investigate the convergence of the corresponding optimal values and minimizing trajectories.
\end{enumerate}

Before continuing, we introduce some notation concerning the well-posedness of obstacle avoidance problems. We say that an obstacle avoidance problem is \emph{feasible} if $\Omega\neq\varnothing$. For boundary conditions $x,y\in M$, we define the \emph{feasibility radius}
\[
R_S(x,y)
:=
\sup_{q\in X_{x,y}}c_S[q]
=
\sup_{q\in X_{x,y}}
\min_{t\in[0,T]}d_g(q(t),S).
\]
Thus, an obstacle avoidance problem is feasible on $X_{x,y}$ if and only if $R_S(x,y)>0$. Since the endpoints belong to the image of every admissible path, we have
\[
0\le R_S(x,y)
\le\min\{d_g(x,S),d_g(y,S)\}<+\infty.
\]
In particular, $R_S(x,y)$ measures the largest clearance achievable by an $H^1$ curve connecting $x$ and $y$. The feasibility radius also behaves naturally under metric inflations of the forbidden region, in the sense that
$$R_{B_r(S)}(x,y) = \max\{0,\,R_S(x,y)-r\}.$$
for all $r \ge 0$.
Thus, inflating the forbidden region by a distance $r$ decreases the feasibility radius by exactly $r$, provided that the resulting avoidance problem remains feasible. We will develop further regularity properties of the feasibility radius in Section~\ref{sec: uniform_safety}.

Our objective in the remainder of this section is to determine when a finite, smooth penalty metric $g_f=g+df\otimes df$ forces its length-minimizing geodesics to lie in $\Omega$. We first derive a quantitative criterion for a single penalty function, then construct parameterized families of penalty functions for which this criterion is eventually satisfied. We subsequently extend the construction to multiple obstacles and to uniform safety guarantees over families of boundary conditions.

\subsection{Safety Guarantees for a Single Penalty Metric}\label{sec: point_obs}

We begin by deriving a quantitative condition under which the length-minimizing geodesics of a single penalty metric are guaranteed to  avoid a prescribed forbidden region. Throughout this subsection, the boundary conditions $x,y\in M$ are fixed, and $R_S(x,y)>0$ denotes the corresponding feasibility radius. We now state the primary sufficient condition for the avoidance of an arbitrary closed forbidden region, written in terms of a fixed \emph{reference trajectory} $\gamma \in \Omega$. While the context and exact argument used here differs significantly, this approach was inspired by the strategy given in \cite{Goodman2022}. 

\begin{theorem}\label{thm: avoidance_point_obs}
    Let $S\subset M$ be non-empty and closed, and let $x,y\in M$ satisfy $R_S(x,y)>0$. Fix $0<r<R_S(x,y)$, and let $\gamma\in X_{x,y}$ satisfy $c_S[\gamma]\ge r$. If $f\in C^\infty(M)$ satisfies:
    \begin{enumerate}
        \item there exists $\kappa \ge0$ such that $\|\grad_g f\|_g\le \kappa$ on $M\setminus B_r(S)$,
        \item
        $\displaystyle \inf_{z\in S}
        \inf_{w\in M\setminus B_r(S)}
        |f(z)-f(w)|
        >
        \frac12
        \sqrt{(1+\kappa)^2L_g[\gamma]^2-d_g(x,y)^2},$
    \end{enumerate}
    then every $g_f$-length minimizing geodesic connecting $x$ to $y$ avoids $S$. Moreover, if $q$ is any such geodesic, then
    $$
    L_g[q]\le(1+\kappa)L_g[\gamma].
    $$
\end{theorem}

\begin{proof}
    Since $(M,g)$ is complete, Lemma \ref{lemma: penalty_completeness} implies that $(M,g_f)$ is complete. Hence, there exists a $g_f$-length minimizing geodesic $q$ connecting $x$ to $y$. Since $c_S[\gamma]\ge r$, the image of $\gamma$ is contained in $M\setminus B_r(S)$, and therefore
    \begin{align*}
        L_{g_f}[\gamma]
        &=\int_0^T
        \sqrt{\|\dot{\gamma}(t)\|_g^2+df(\dot{\gamma}(t))^2}\,dt\\
        &\le
        \int_0^T
        \left(\|\dot{\gamma}(t)\|_g
        +|df(\dot{\gamma}(t))|\right)\,dt\\
        &\le(1+\kappa)L_g[\gamma].
    \end{align*}
    Since $q$ is $g_f$-length minimizing,
    \begin{equation}\label{eq: reference_path_bound}
        L_{g_f}[q]\le L_{g_f}[\gamma]
        \le(1+\kappa)L_g[\gamma].
    \end{equation}

    We now seek a lower bound on $L_{g_f}$ through which a contradiction will be derived under the assumptions of the theorem. To that end, suppose towards contradiction that $q(t_0)\in S$ for some $t_0\in[0,T]$, and define
    $$
    A:= \inf_{z\in S}
    \inf_{w\in M\setminus B_r(S)}
    |f(z)-f(w)|.
    $$
    Since $c_S[\gamma]\ge r$, both boundary points $x$ and $y$ belong to $M\setminus B_r(S)$, and therefore
    $$
    |f(q(t_0))-f(x)|\ge A,
    \qquad
    |f(q(t_0))-f(y)|\ge A.
    $$
    Moreover, Corollary \ref{cor: penalty_distance_bound} gives
    \begin{align*}
        L_{g_f}[q]
        &=
        d_{g_f}(x,q(t_0))
        +
        d_{g_f}(q(t_0),y) \ge
        \sqrt{d_g(x,q(t_0))^2+A^2}
        +
        \sqrt{d_g(q(t_0),y)^2+A^2}.
    \end{align*}
    Since $h(s):=\sqrt{s^2+A^2}$ is convex and nondecreasing on $[0,\infty)$, Jensen's inequality and the triangle inequality yield
    \begin{align*}
    L_{g_f}[q]
    &\ge h\bigl(d_g(x,q(t_0))\bigr)
    +h\bigl(d_g(q(t_0),y)\bigr)\\
    &\ge 2h\left(\frac{d_g(x,q(t_0))+d_g(q(t_0),y)}{2}\right)\\
    &\ge 2h\left(\frac{d_g(x,y)}{2}\right)\\
    &=\sqrt{d_g(x,y)^2+4A^2}.
    \end{align*}
    Combining this with \eqref{eq: reference_path_bound}, we obtain
    $$
    A
    \le
    \frac12
    \sqrt{(1+\kappa)^2L_g[\gamma]^2-d_g(x,y)^2},
    $$
    contradicting the second assumption. Therefore, $q(t)\notin S$ for every $t\in[0,T]$. Since $S$ is closed and $q$ is continuous on a compact interval, it follows that $c_S[q]>0$, and hence $q\in\Omega$.

    Finally,
    $$
    L_g[q]\le L_{g_f}[q]
    \le L_{g_f}[\gamma]
    \le(1+\kappa)L_g[\gamma],
    $$
    which proves the final claim.
\end{proof}

Theorem \ref{thm: avoidance_point_obs} separates the penalty design into two competing requirements. The first controls the additional cost incurred by a feasible reference trajectory, while the second forces any trajectory entering the forbidden region to accumulate a sufficiently large modified distance.

An especially useful situation occurs when $f$ vanishes outside $B_r(S)$. In this case, $\grad_g f=0$ on $M\setminus B_r(S)$, so that we may take $\kappa=0$. The sufficient condition then reduces to
$$
\inf_{z\in S}|f(z)|
>
\frac12
\sqrt{L_g[\gamma]^2-d_g(x,y)^2}.
$$
Moreover, the minimizing geodesic satisfies $L_g[q]\le L_g[\gamma]$.

The positive separation between $S$ and the image of the reference path is important for such supported penalties. If instead $\supp(f)\subseteq S$, smoothness forces $f$ to vanish on $\partial S$. Consequently, whenever $\partial S$ is non-empty,
$$
\inf_{z\in S}
\inf_{w\in M\setminus S}
|f(z)-f(w)|=0.
$$
Thus, a finite smooth penalty supported only on the forbidden region cannot satisfy the barrier condition of Theorem \ref{thm: avoidance_point_obs}. The construction requires a buffer region in which the penalty can transition between its values on the forbidden region and its values along a feasible reference trajectory.

\subsection{Avoidance Families}\label{sec: avoidance_families}
Theorem \ref{thm: avoidance_point_obs} provides a quantitative safety criterion for a single penalty function, but its hypotheses depend on a particular reference trajectory and on an explicit lower bound for the separation of the penalty values. Rather than attempting to tune a single function directly, it is useful to construct families for which the required separation becomes arbitrarily large while the gradients remain controlled away from the forbidden region.

\begin{definition}\label{def: avoidance_family}
    Let $S\subset M$ be non-empty and closed, let
    $(\mathcal{I},\ge)$ be a directed set, and let
    $\mathcal{F}=(f_\tau)_{\tau\in\mathcal{I}}$ be a family of smooth scalar
    fields on $M$. We say that $\mathcal{F}$ is an
    \textbf{avoidance family} adapted to $S$ if, for every
    $r>0$ such that $M\setminus B_r(S)\ne\emptyset$, there exists
    a constant $\kappa_r\ge0$ such that, for every $C>0$, there exists
    $\tau^\ast\in\mathcal{I}$ for which the following conditions hold
    for every $\tau\ge\tau^\ast$:
    \begin{enumerate}
        \item \textbf{(Bounded Gradient)}
        $$
        \sup_{x\in M\setminus B_r(S)}
        \|\grad_g f_\tau(x)\|_g
        \le \kappa_r.
        $$

        \item \textbf{(Barrier Blow-Up)}
        $$
        \inf_{x\in S}
        \inf_{y\in M\setminus B_r(S)}
        |f_\tau(x)-f_\tau(y)|
        \ge C.
        $$
    \end{enumerate}

    We say that $\mathcal{F}$ is a
    \textbf{uniform avoidance family} if, in addition, there exist
    a function $\alpha:(0,\infty)\to(0,\infty)$ satisfying
    $\alpha(r)\to0$ as $r\to0^+$ and a selection
    $\tau:(0,\infty)\to\mathcal{I}$, cofinal as $r\to0^+$,
    such that
    \begin{equation}\label{eq: uniform_avoidance}
        \sup_{x\in M\setminus B_r(S)}
        \|\grad_g f_{\tau(r)}(x)\|_g
        \le\alpha(r)
    \end{equation}
    whenever $r>0$ and
    $M\setminus B_r(S)\ne\emptyset$.
\end{definition}

The distinction between avoidance families and uniform avoidance families
reflects the different roles required of the penalty functions. The barrier
blow-up condition guarantees that trajectories entering the forbidden region
eventually incur an arbitrarily large modified distance, while the bounded
gradient condition prevents excessive metric distortion along trajectories
which remain a fixed positive distance from the forbidden region. The stronger
uniform condition \eqref{eq: uniform_avoidance} additionally provides a
selection of penalties whose metric distortion vanishes outside shrinking
neighborhoods of $S$. This property will be used in Section \ref{sec: Gamma}
to construct recovery sequences for the hard state-constrained variational
problem.

The existence of such families does not require the distance function
$d_g(\cdot,S)$ to be smooth. Instead, they can be constructed directly
using smooth cutoff functions.

\begin{lemma}\label{lemma: indicating_avoidance_families}
    Let $S\subset M$ be non-empty, closed, and proper. Then there exists
    a uniform avoidance family $(f_n)_{n\in\N}$ adapted to $S$.
\end{lemma}

\begin{proof}
    Let $(r_n)_{n\in\N}$ be any positive sequence satisfying
    $r_n\to0$, and let $(A_n)_{n\in\N}$ be any positive sequence
    satisfying $A_n\to+\infty$. Since $S$ is closed and
    $
    S\subset B_{r_n}(S),
    $
    for every $n\in\N$, there exists a sequence of smooth functions
    $\chi_n:M\to[0,1]$ such that
    $$
    \chi_n\equiv1
    \quad\text{on }S,
    \qquad
    \supp(\chi_n)\subset B_{r_n}(S).
    $$
    Define $f_n:=A_n\chi_n$, and fix any $r>0$ such that
    $M\setminus B_r(S)\ne\emptyset$. For all sufficiently large $n$,
    we have $r_n<r$, and hence
    $$
    \supp(f_n)\subset B_{r_n}(S)
    \subset B_r(S).
    $$
    Therefore,
    $
    \grad_g f_n=0$
    on $ M\setminus B_r(S)$
    for all sufficiently large $n$. This proves the eventual
    bounded-gradient condition, with $\kappa_r=0$.

    For the same values of $n$, if $x\in S$ and
    $y\in M\setminus B_r(S)$, then $f_n(x)=A_n$ and $f_n(y)=0$.
    Consequently,
    $$
    \inf_{x\in S}
    \inf_{y\in M\setminus B_r(S)}
    |f_n(x)-f_n(y)|
    =A_n\to+\infty,
    $$
    which proves the barrier blow-up condition.

    Finally, for each $r>0$, choose $n(r)$ so that
    $r_{n(r)}<r$ and $n(r)\to\infty$ as
    $r\to0^+$. Then
    $
    \supp(f_{n(r)})
    \subset B_r(S),
    $
    and hence
    $$
    \sup_{x\in M\setminus B_r(S)}
    \|\grad_g f_{n(r)}(x)\|_g
    =0.
    $$
    Thus, taking for example $\alpha(r)=r$ gives
    \eqref{eq: uniform_avoidance}, while $n(r)\to\infty$
    ensures that the selection is cofinal. Therefore,
    $(f_n)_{n\in\N}$ is a uniform avoidance family.
\end{proof}

The safety criterion of Theorem \ref{thm: avoidance_point_obs}
can now be expressed directly in terms of avoidance families.

\begin{corollary}\label{cor: safety_guarantees_general}
    Let $S\subset M$ be non-empty and closed, and let
    $x,y\in M$ satisfy $R_S(x,y)>0$. Suppose that
    $(f_\tau)_{\tau\in\mathcal{I}}$ is an avoidance family
    adapted to $S$, and define
    $$
    g_\tau:=g+df_\tau\otimes df_\tau.
    $$
    Then there exists $\tau^\ast\in\mathcal{I}$ such that
    every $g_\tau$-length minimizing geodesic connecting
    $x$ to $y$  avoids $S$ for every
    $\tau\ge\tau^\ast$.
\end{corollary}

\begin{proof}
    Fix any $0<r<R_S(x,y)$. By the definition of the
    feasibility radius, there exists a reference path
    $\gamma\in X_{x,y}$ satisfying $c_S[\gamma]\ge r$.
    Since $(f_\tau)_{\tau\in\mathcal{I}}$ is an avoidance
    family, there exist $\kappa_r\ge0$ and
    $\tau_0\in\mathcal{I}$ such that
    $$
    \sup_{z\in M\setminus B_r(S)}
    \|\grad_g f_\tau(z)\|_g
    \le \kappa_r
    $$
    for every $\tau\ge\tau_0$. Moreover, by the barrier
    blow-up condition, there exists $\tau_1\in\mathcal{I}$
    such that
    $$
    \inf_{z\in S}
    \inf_{w\in M\setminus B_r(S)}
    |f_\tau(z)-f_\tau(w)|
    >
    \frac12
    \sqrt{
        (1+\kappa_r)^2L_g[\gamma]^2
        -
        d_g(x,y)^2
    }
    $$
    for every $\tau\ge\tau_1$. Since $\mathcal{I}$ is
    directed, there exists $\tau^\ast\in\mathcal{I}$
    satisfying $\tau^\ast\ge\tau_0,\tau_1$. The conclusion
    then follows from Theorem \ref{thm: avoidance_point_obs}.
\end{proof}

Thus, whenever $R_S(x,y)>0$, finite smooth penalty metrics can be chosen
so that their length-minimizing geodesics eventually avoid the
forbidden region. The uniform subclass additionally controls the behavior
of the metrics away from shrinking neighborhoods of $S$, which is not
needed for avoidance, but will be important in Section
\ref{sec: Gamma} for providing the link between these safety guarantees
and the variational limit of the energy functionals of penalty metrics.

\subsection{Decompositions of Obstacles}\label{sec: bounded_obs}

The previous results treat a general forbidden region $S$ through a single scalar penalty function. In many applications, however, it is natural to represent the forbidden region as a finite union
$$
S=\bigcup_{i=1}^k S_i
$$
and construct a penalty function for each component separately. This is useful both theoretically and computationally, since the geometry of the individual sub-obstacles may be considerably simpler than that of their union.

A direct approach would be to define $f_\tau=\sum_{i=1}^k f_\tau^i$, where $f_\tau^i$ denotes some avoidance family adapted to $S_i$, and use the corresponding penalty metric $g+df_\tau\otimes df_\tau$. This leads to the penalty term
$$
df_\tau\otimes df_\tau
=
\sum_{i=1}^k df_\tau^i\otimes df_\tau^i
+
\sum_{i<j}
\left(
df_\tau^i\otimes df_\tau^j
+
df_\tau^j\otimes df_\tau^i
\right).
$$
The drawback is that the cross terms need not be positive semi-definite. In particular, when two penalty functions vary in opposite directions along a tangent vector, their contributions can partially cancel. Thus, even if each $f_\tau^i$ individually defines an avoidance family for $S_i$, their sum need not retain the same barrier structure.

For this reason, we instead consider the \textit{decoupled penalty metric}
\begin{equation}\label{eq: decoupled_penalty_metric}
    g_\tau^d
    :=
    g+\sum_{i=1}^k
    df_\tau^i\otimes df_\tau^i.
\end{equation}
Each component then contributes independently and non-negatively to the modified length. The graph interpretation of Section \ref{sec: Gordonian} also extends directly to this setting. Indeed, $(M,g_\tau^d)$ is isometric to the graph
$$
G(f_\tau^1,\ldots,f_\tau^k)
:=
\left\{
\left(q,f_\tau^1(q),\ldots,f_\tau^k(q)\right)
\ \middle|\
q\in M
\right\} 
$$
equipped with the metric induced by its inclusion into
$(M\times\R^k,g\oplus g_{\mathrm{Euc}})$. Consequently,
\begin{equation}\label{eq: multigraph_distance_bound}
    d_{g_\tau^d}(x,y)^2
    \ge
    d_g(x,y)^2
    +
    \sum_{i=1}^k
    (f_\tau^i(x)-f_\tau^i(y))^2
\end{equation}
for all $x,y\in M$. This estimate allows the safety argument of Theorem \ref{thm: avoidance_point_obs} to be applied simultaneously to finitely many obstacles.

\begin{theorem}\label{thm: decomp_obs_avoid}
    Let $S_1,\ldots,S_k\subset M$ be non-empty, closed subsets, and define
    $$
    S:=\bigcup_{i=1}^k S_i.
    $$
    Let $x,y\in M$ satisfy $R_S(x,y)>0$, and fix
    $0<r<R_S(x,y)$. For each $i=1,\ldots,k$, let
    $(f_\tau^i)_{\tau\in\mathcal{I}}$ be an avoidance family
    adapted to $S_i$, where all families are indexed by
    the same directed set $\mathcal{I}$. Then there exists
    $\tau^\ast\in\mathcal{I}$ such that every
    $g_\tau^d$-length minimizing geodesic connecting
    $x$ to $y$  avoids $S$ for every
    $\tau\ge\tau^\ast$, where $g_\tau^d$ is given by
    \eqref{eq: decoupled_penalty_metric}.
\end{theorem}

\begin{proof}
    Since $r<R_S(x,y)$, there exists a reference path
    $\gamma\in X_{x,y}$ satisfying $c_S[\gamma]\ge r$.
    Since
    $$
    d_g(z,S)=\min_{1\le i\le k}d_g(z,S_i),
    $$
    the image of $\gamma$ lies in
    $M\setminus B_r(S_i)$ for every $i=1,\ldots,k$.

    For each $i$, the eventual bounded-gradient property
    provides constants $\kappa_i\ge0$ and parameters
    $\tau_i\in\mathcal{I}$ such that
    $$
    \sup_{z\in M\setminus B_r(S_i)}
    \|\grad_gf_\tau^i(z)\|_g
    \le \kappa_i
    $$
    whenever $\tau\ge\tau_i$. Since $\mathcal{I}$ is directed
    and the collection of obstacles is finite, there exists
    $\tau_0\in\mathcal{I}$ such that these estimates hold
    simultaneously for every $i$ whenever $\tau\ge\tau_0$.
    Define
    $\displaystyle 
    \kappa^2:=\sum_{i=1}^k \kappa_i^2.
    $
    Then,
    \begin{align*}
        L_{g_\tau^d}[\gamma]
        &=
        \int_0^T
        \sqrt{
            \|\dot{\gamma}(t)\|_g^2+
            \sum_{i=1}^k
            df_\tau^i(\dot{\gamma}(t))^2
        }\,dt\\
        &\le
        \sqrt{1+\kappa^2}\,L_g[\gamma]
    \end{align*}
    for every $\tau\ge\tau_0$. Since $g_\tau^d-g$ is positive semi-definite,
    Lemma \ref{lemma: penalty_completeness} implies that
    $g_\tau^d$ is complete. Let $q_\tau$ be a
    $g_\tau^d$-length minimizing geodesic connecting
    $x$ to $y$. Then
    \begin{equation}\label{eq: decoupled_reference_bound}
        L_{g_\tau^d}[q_\tau]
        \le
        L_{g_\tau^d}[\gamma]
        \le
        \sqrt{1+\kappa^2}\,L_g[\gamma].
    \end{equation}

    Suppose towards contradiction that
    $q_\tau(t_0)\in S$ for some $t_0\in[0,T]$.
    Since $S$ is a finite union, there exists some
    $i\in\{1,\ldots,k\}$ such that
    $
    q_\tau(t_0)\in S_i.
    $
    Moreover, $x\in M\setminus B_r(S_i)$.
    By \eqref{eq: multigraph_distance_bound},
    \begin{align*}
        |f_\tau^i(q_\tau(t_0))-f_\tau^i(x)|
        &\le
        d_{g_\tau^d}(x,q_\tau(t_0))\\
        &\le
        L_{g_\tau^d}[q_\tau]\\
        &\le
        \sqrt{1+\kappa^2}\,L_g[\gamma].
    \end{align*}

    On the other hand, the barrier blow-up property
    of $(f_\tau^i)$ implies that
    $$
    \inf_{z\in S_i}
    \inf_{w\in M\setminus B_r(S_i)}
    |f_\tau^i(z)-f_\tau^i(w)|
    >
    \sqrt{1+\kappa^2}\,L_g[\gamma]
    $$
    for all sufficiently large $\tau$. Since there
    are only finitely many sub-obstacles, a common
    parameter can be chosen so that this inequality
    holds for every $i$. This contradicts the
    preceding estimate. Hence, for all sufficiently
    large $\tau$, the image of $q_\tau$ is disjoint
    from $S$, and therefore $q_\tau$  avoids
    $S$.
\end{proof}

Theorem \ref{thm: decomp_obs_avoid} shows that the penalty design may be carried out independently for finitely many sub-obstacles, provided that their contributions are kept separate at the metric level. The use of a common parameter $\tau$ is only for notational convenience. More generally, each family may be indexed independently, with the same argument applied after choosing the parameters sufficiently large for all components.

We observe that, rather than constructing a penalty directly from the geometry of the full forbidden region, it is enough to prevent a trajectory from crossing its boundary. A particularly useful application then occurs when $\partial S$ is compact. In such a case, for every $\varepsilon>0$, $\partial S$ can admits a finite covering by geodesic balls of radius $\varepsilon$, so that avoiding the full forbidden region $S$ can be reduced to finitely many simultaneous point-obstacle avoidance problems.

\begin{corollary}\label{cor: bounded_obstacle_decomposition}
    Suppose $S\subset M$ is non-empty, closed, and has compact boundary. Let $x,y\in M$ satisfy
    $R_S(x,y)>0$. Choose
    $
    0<\varepsilon<R_S(x,y),
    $
    and let $P\subset\partial S$ be a finite set
    satisfying
    $$
    \partial S
    \subset
    \bigcup_{p\in P}B_\varepsilon(p).
    $$
    For every $p\in P$, define
    $
    S_p:=\overline{B}_\varepsilon(p),
    $
    and let $(f_\tau^p)_{\tau\in\mathcal{I}}$ be
    an avoidance family adapted to $S_p$. Consider the decoupled penalty metric
    $$
    g_\tau^P
    :=
    g+\sum_{p\in P}df_\tau^p\otimes df_\tau^p.
    $$
    Then there exists $\tau^\ast\in\mathcal{I}$
    such that every $g_\tau^P$-length minimizing
    geodesic connecting $x$ to $y$ 
    avoids $S$ for every $\tau\ge\tau^\ast$.
\end{corollary}

\begin{proof}
    Choose $r$ such that
    $
    \varepsilon<r<R_S(x,y),
    $
    and let $\gamma\in X_{x,y}$ be a reference
    path satisfying $c_S[\gamma]\ge r$.
    If $p\in P\subset\partial S$, then
    $p\in S$, and therefore, by the triangle
    inequality,
    $$
    d_g(\gamma(t),p)
    \ge d_g(\gamma(t),S)
    \ge r
    $$
    for every $t\in[0,T]$.
    Consequently,
    $
    d_g(\gamma(t),S_p)
    \ge r-\varepsilon>0
    $
    for every $p\in P$ and $t\in[0,T]$.

    Define
    $$
    S_P:=\bigcup_{p\in P}S_p.
    $$
    Since $P$ is finite, it follows that
    $
    R_{S_P}(x,y)\ge r-\varepsilon>0.
    $
    Applying Theorem \ref{thm: decomp_obs_avoid}
    to the finite collection of closed obstacles
    $(S_p)_{p\in P}$, we obtain some
    $\tau^\ast\in\mathcal{I}$ such that every
    $g_\tau^P$-length minimizing geodesic
    $q_\tau$ satisfies
    $$
    q_\tau([0,T])\cap S_P=\emptyset
    $$
    whenever $\tau\ge\tau^\ast$. In particular,
    since
    $
    \partial S\subset S_P,
    $
    we have
    $
    q_\tau([0,T])\cap\partial S=\emptyset.
    $
    Since $R_S(x,y)>0$, both boundary points
    $x$ and $y$ lie outside $S$. If $q_\tau$
    were to intersect $S$, continuity would
    force it to cross $\partial S$,
    contradicting the preceding conclusion.
    Thus, $q_\tau$  avoids $S$.
\end{proof}

Since uniformly avoiding families will often be constructed as functions of the Riemannian distance $d_g(\cdot, S)$, the preceding corollary is especially useful when the distance to the forbidden region is difficult to construct or approximate directly. In particular, we are free to replace the original forbidden region by finitely many small geodesic balls centered along its boundary, while retaining the same safety guarantee. 

\subsection{Uniform Safety over Boundary Conditions}
\label{sec: uniform_safety}
\label{sec: convexity}

The safety guarantees obtained thus far concern fixed boundary conditions. We now consider the stronger question of whether a single penalty metric can guarantee obstacle avoidance uniformly over an entire set of possible boundary data. For this purpose, it is useful to introduce the following notion.

\begin{definition}\label{def: geodesic_confinement}
    Let $\mathcal{B}\subseteq\mathcal{D}\subseteq M$, and let $g$ be a Riemannian metric on $M$. We say that the pair $(\mathcal{B},\mathcal{D})$ is \textbf{geodesically confined} with respect to $g$ if every $g$-length minimizing geodesic $q:[0,T]\to M$ satisfying
    $
    q(0),q(T)\in\mathcal{B}
    $
    also satisfies
    $
    q([0,T])\subseteq\mathcal{D}.
    $
\end{definition}

Thus, $\mathcal{B}$ specifies a set of admissible \emph{boundary conditions}, while $\mathcal{D}$ specifies a \emph{domain} in which the corresponding length-minimizing geodesics are required to remain. Notice that geodesic confinement concerns only length-minimizing geodesic segments between the prescribed boundary conditions. It is not an invariance property for the geodesic flow, nor does it require the property to be fulfilled for geodesic segments which are not length-minimizing.

\begin{remark}
    When $\mathcal{B}=\mathcal{D}$, geodesic confinement requires that every length-minimizing geodesic with endpoints in $\mathcal{D}$ remain within $\mathcal{D}$. This is closely related to the usual notion of geodesic convexity. In particular, every strongly geodesically convex set has this property, although geodesic confinement does not require uniqueness of the minimizing geodesic.
\end{remark}

Recall that $R_S(x,y)$ denotes the feasibility radius associated with the forbidden region $S$ and boundary conditions $x,y\in M$. For a set of possible boundary conditions, we introduce the corresponding uniform notion.

\begin{definition}\label{def: uniform_feasibility}
    Let $S\subset M$ be non-empty and closed, and let $K\subset M$ be non-empty. The \textbf{uniform feasibility radius} of $K$ with respect to $S$ is defined by
    $$
    R_S(K):=\inf_{x,y\in K}R_S(x,y),
    $$
    with the convention that $R_S(\emptyset)=+\infty$. We say that $K$ is \textbf{uniformly feasible} with respect to $S$ if $R_S(K)>0$.
\end{definition}

Thus, $r<R_S(K)$ means that every pair of boundary conditions in $K$ can be joined by a finite-energy path whose clearance from $S$ is strictly larger than $r$. We begin by establishing some basic regularity properties of $R_S$.

\begin{lemma}\label{lemma: feasibility_lsc}
    The feasibility radius
    $
    R_S:M\times M\to[0,\infty)
    $
    is lower semicontinuous. Consequently, if $K\subset M$ is compact and
    $
    R_S(x,y)>r
    $
    for every $x,y\in K$, then
    $
    R_S(K)>r.
    $
    In particular, if $R_S(x,y)>0$ for every $x,y\in K$, then $K$ is uniformly feasible.
\end{lemma}

\begin{proof}
    Fix $r\ge0$, and consider the superlevel set
    $$
    \mathcal{O}_r
    :=
    \{(x,y)\in M\times M\mid R_S(x,y)>r\}.
    $$
    We show that $\mathcal{O}_r$ is open. Let $(x,y)\in\mathcal{O}_r$, and consider the open submanifold
    $$U:= M \setminus \overline{B_r(S)} = \{p\in M\mid d_g(p,S)>r\}.
    $$ 
    By the definition of $R_S(x,y)$, there exists a finite-energy path $\gamma$ connecting $x$ to $y$ whose imagine is contained in $U$. In particular, $x,y\in U$. Choose strongly geodesically convex neighborhoods $V_x$ and $V_y$ of $x$ and $y$, respectively, whose closures are contained in $U$. For any $x'\in V_x$ and $y'\in V_y$, join $x'$ to $x$ and $y$ to $y'$ by the corresponding minimizing geodesic segments contained in $V_x$ and $V_y$, and concatenate these segments with $\gamma$. The resulting finite-energy path connects $x'$ to $y'$ and remains entirely in $U$. Since its image is compact, its distance from $S$ has a minimum strictly greater than $r$. Consequently, 
    $R_S(x',y')>r,$
    and therefore $V_x\times V_y\subseteq\mathcal{O}_r$, proving that $\mathcal{O}_r$ is open. Thus, $R_S$ is lower semicontinuous.

    If $K$ is compact, then $K\times K$ is compact, and the lower semicontinuous function $R_S$ realizes its minimum on $K\times K$. Hence, if $R_S(x,y)>r$ for every $x,y\in K$, then
    $\displaystyle R_S(K)=\min_{x,y\in K}R_S(x,y)>r.$
\end{proof}

Uniform feasibility gives not only a reference path for every pair of boundary conditions, but also a uniform bound on the lengths of such reference paths.

\begin{lemma}\label{lemma: uniform_reference_paths}
    Let $S\subset M$ be non-empty and closed, and let $K\subset M$ be non-empty, compact, and uniformly feasible. Suppose that
    $
    0<r<R_S(K).
    $
    Then there exists a constant $D>0$ such that, for every $x,y\in K$, there exists a piecewise smooth path $\gamma_{x,y}:[0,T]\to M$ satisfying
    $$
    \gamma_{x,y}(0)=x,
    \qquad
    \gamma_{x,y}(T)=y, \qquad c_S[\gamma_{x,y}] > r, \qquad L_g[\gamma_{x,y}] \le D.$$
\end{lemma}

\begin{proof}
    Consider the open submanifold
    $$
    U:= M \setminus \overline{B_r(S)} = \{p\in M\mid d_g(p,S)>r\}.
    $$
    Since $r<R_S(K)\le R_S(x,y)$ for every $x,y\in K$, any two points in $K$ can be joined by a path whose distance from $S$ is strictly greater than $r$. Hence, $K$ is contained in a single path component $U_0$ of $U$.

    Let $d_{U_0}$ denote the intrinsic Riemannian distance on $U_0$. Since $d_{U_0}$ is continuous and $K\times K$ is compact,
    $$
    D_0:=\max_{x,y\in K}d_{U_0}(x,y)<+\infty.
    $$
    For each $x,y\in K$, choose a piecewise smooth curve $\gamma_{x,y}$ contained in $U_0$ such that
    $$
    L_g[\gamma_{x,y}]
    <
    d_{U_0}(x,y)+1
    \le D_0+1.
    $$
    Since the image of $\gamma_{x,y}$ is compact and contained in $U_0\subset U$, its distance from $S$ has a minimum strictly greater than $r$. Taking $D:=D_0+1$ proves the result.
\end{proof}

We can now obtain a safety guarantee which is uniform over a compact set of boundary conditions.

\begin{proposition}\label{prop: uniform_safety_compact}
    Let $S\subset M$ be non-empty and closed, and let $K\subset M$ be non-empty, compact, and uniformly feasible. Let $(f_\tau)_{\tau\in\mathcal{I}}$ be an avoidance family adapted to $S$, and define
    $$
    g_\tau:=g+df_\tau\otimes df_\tau.
    $$
    Then there exists $\tau^\ast\in\mathcal{I}$ such that, for every $\tau\ge\tau^\ast$ and every $x,y\in K$, every $g_\tau$-length minimizing geodesic connecting $x$ to $y$  avoids $S$.
\end{proposition}

\begin{proof}
    Fix $0<r<R_S(K)$. By Lemma \ref{lemma: uniform_reference_paths}, there exists $D>0$ such that for every $x,y\in K$ we may choose a reference path $\gamma_{x,y}$ satisfying
    $$
    \min_{t\in[0,T]}d_g(\gamma_{x,y}(t),S)>r,
    \qquad
    L_g[\gamma_{x,y}]\le D.
    $$
    By the bounded-gradient condition, there exist $\kappa_r\ge0$ and $\tau_0\in\mathcal{I}$ such that
    $$
    \sup_{z\in M\setminus B_r(S)}
    \|\grad_g f_\tau(z)\|_g
    \le \kappa_r
    $$
    for every $\tau\ge\tau_0$. For these values of $\tau$, the right-hand side of the safety condition in Theorem \ref{thm: avoidance_point_obs} satisfies
    \begin{align*}
        \frac12
        \sqrt{
            (1+\kappa_r)^2L_g[\gamma_{x,y}]^2
            -d_g(x,y)^2
        }
        \le
        \frac12(1+\kappa_r)D
    \end{align*}
    uniformly for all $x,y\in K$.

    By the barrier blow-up assumption, there exists $\tau_1\in\mathcal{I}$ such that
    $$
    \inf_{z\in S}
    \inf_{w\in M\setminus B_r(S)}
    |f_\tau(z)-f_\tau(w)|
    >
    \frac12(1+\kappa_r)D
    $$
    for every $\tau\ge\tau_1$. Since $\mathcal{I}$ is directed, there exists $\tau^\ast\in\mathcal{I}$ satisfying $\tau^\ast\ge\max\{\tau_0,\tau_1\}$.

    For every $\tau\ge\tau^\ast$ and every $x,y\in K$, the hypotheses of Theorem \ref{thm: avoidance_point_obs} are therefore satisfied with boundary conditions $x,y$ and reference trajectory $\gamma_{x,y}$. Hence, every $g_\tau$-length minimizing geodesic connecting $x$ to $y$  avoids $S$.
\end{proof}

Proposition \ref{prop: uniform_safety_compact} replaces the pointwise choice of a penalty parameter by a single parameter which works simultaneously for all boundary conditions in $K$. We now use this fact to extend the safety guarantee from a compact set separating the forbidden region from the admissible boundary conditions to an entire region of the manifold.

\begin{theorem}\label{thm: uniform_boundary_safety}
    Let $S\subset M$ be non-empty and closed, and let $U\subset M$ be an open set containing $S$. Suppose that
    $
    K:=\partial U
    $
    is non-empty, compact, and uniformly feasible with respect to $S$.
    Then, for every avoidance family
    $(f_\tau)_{\tau\in\mathcal{I}}$ adapted to $S$, there exists some
    $\tau^\ast\in\mathcal{I}$ such that
    $$
    \left(M\setminus U,\ M\setminus S\right)
    $$
    is geodesically confined with respect to the penalty metric
    $
    g_\tau:=g+df_\tau\otimes df_\tau
    $
    for every $\tau\ge\tau^\ast$.
\end{theorem}

\begin{proof}
    Since $K$ is compact and uniformly feasible, Proposition \ref{prop: uniform_safety_compact} implies that there exists $\tau^\ast\in\mathcal{I}$ such that, for every $\tau\ge\tau^\ast$, every $g_\tau$-length minimizing geodesic with endpoints in $K$  avoids $S$.

    Fix $\tau\ge\tau^\ast$, let $q_0,q_T\in M\setminus U$, and let $q:[0,T]\to M$ be a $g_\tau$-length minimizing geodesic satisfying
    $$
    q(0)=q_0,\qquad q(T)=q_T.
    $$
    We claim that $q([0,T])\subset M\setminus S$.

    Suppose towards contradiction that $q(t_1)\in S$ for some $t_1\in[0,T]$. Since $S\subset U$ and both endpoints lie outside $U$, continuity implies that there exist
    $
    0\le t_0<t_1<t_2\le T
    $
    such that
    $
    q(t_0),q(t_2)\in\partial U=K.
    $
    Since every subsegment of a length-minimizing geodesic is itself length minimizing, the restriction $q|_{[t_0,t_2]}$ is a $g_\tau$-length minimizing geodesic connecting two points of $K$. By the choice of $\tau^\ast$, it must therefore  avoid $S$, so that
    $
    q([t_0,t_2])\cap S=\emptyset.
    $
    But this contradicts the assumption that $q(t_1)\in S$, and hence
    $
    q([0,T])\subset M\setminus S.
    $ Since $q_0, q_T \in M \setminus U$ were arbitrary, and $q(t)$ was an arbitrary length-minimizing geodesic, the claim is proven. 
\end{proof}

Theorem \ref{thm: uniform_boundary_safety} provides a uniform avoidance guarantee without requiring the admissible boundary conditions to form a compact set. Instead, it is sufficient to identify a compact, uniformly feasible set which separates the forbidden region from the admissible boundary conditions. In particular, the boundary of the separating region need not coincide with the boundary of the forbidden region itself.
An especially natural choice is to take $U$ to be a geodesic ball of the forbidden region itself, which leads to the following corollary:

\begin{corollary}\label{cor: uniform_offset_safety}
    Let $S\subset M$ be non-empty and closed with compact boundary. Suppose that, for some $\rho>0$, $K_\rho := \partial B_\rho(S)$
    is non-empty and uniformly feasible with respect to $S$. Then, for every avoidance family
    $(f_\tau)_{\tau\in\mathcal{I}}$ adapted to $S$, there exists $\tau^\ast\in\mathcal{I}$ such that
    $$
    \left(
        M \setminus B_\rho(S), \,
        M\setminus S
    \right)
    $$
    is geodesically confined with respect to
    $
    g_\tau:=g+df_\tau\otimes df_\tau
    $
    for every $\tau\ge\tau^\ast$.
\end{corollary}

\begin{proof}
    Apply Theorem \ref{thm: uniform_boundary_safety} with $U=U_\rho$. By construction, $S\subset U_\rho$, and the boundary $K_\rho=\partial U_\rho$ is non-empty, compact, and uniformly feasible.
\end{proof}

In practice, the uniform avoidance guarantee therefore depends on the existence of a compact, uniformly feasible separating set. For distance-level sets, this amounts to finding some $\rho>0$ for which $K_\rho$ is non-empty and $R_S(K_\rho)>0$. We next investigate how the feasibility radius behaves as the separating set is moved farther from the forbidden region.

\begin{lemma}\label{lemma: feasibility_monotonicity}
    Let $S\subset M$ be non-empty and closed.
    Then the map $\displaystyle\rho\mapsto R_S(\partial B_\rho(S))$ is non-decreasing.
\end{lemma}

\begin{proof}
    Fix $0<r<\rho$, and let $K_\rho := \partial B_\rho(S)$. If $K_\rho=\emptyset$, then
    $R_S(K_\rho)=+\infty$ and there is nothing to prove. We therefore assume that $K_\rho\ne\emptyset$. In particular, $K_r\ne\emptyset$. Similarly, if $R_S(K_r)=0$, the conclusion is immediate, so suppose that
    $R_S(K_r)>0.$

    Let $x,y\in K_\rho$. Since $S$ is closed and $(M,g)$ is complete, there exist $x_0,y_0\in S$ satisfying
    $d_g(x,x_0)=d_g(y,y_0)=\rho.$
    Let $\sigma_x,\sigma_y:[0,\rho]\to M$ be unit-speed length-minimizing geodesics from $x_0$ to $x$ and from $y_0$ to $y$, respectively. We claim that
    $$d_g(\sigma_x(t),S)=t,
    \qquad \forall t\in[0,\rho].$$
    Since $x_0\in S$ and $\sigma_x$ is parameterized by arclength, it is clear that
    $\displaystyle 
    d_g(\sigma_x(t),S)
    \le L_g[\sigma_x|_{[0,t]}]=t.
    $
    Conversely, the triangle inequality gives
    $$\rho=d_g(x,S)
    \le d_g(x,\sigma_x(t))+d_g(\sigma_x(t),S)
    =\rho-t+d_g(\sigma_x(t),S),$$
    and hence $d_g(\sigma_x(t),S)\ge t$. Thus equality holds. The same argument applies to $\sigma_y$. It follows that $x_r:=\sigma_x(r)$ and $y_r:=\sigma_y(r)$ belong to $K_r$, and that the segments $\sigma_x|_{[r,\rho]}$ and $\sigma_y|_{[r,\rho]}$ remain at distance at least $r$ from $S$.

    Now fix $0<a<R_S(K_r)$. Since $x_r,y_r\in K_r$, we have 
    $
    R_S(x_r,y_r)\ge R_S(K_r)>a.
    $
    Hence, by the definition of the feasibility radius, there exists a finite-energy curve $\gamma_r$ connecting $x_r$ to $y_r$ whose distance from $S$ is strictly greater than $a$. Moreover, since every curve with an endpoint in $K_r$ has clearance at most $r$, we have
    $
    R_S(K_r)\le r,
    $
    and therefore $a<r$.

    Concatenating the reverse of $\sigma_x|_{[r,\rho]}$, the curve $\gamma_r$, and $\sigma_y|_{[r,\rho]}$ produces a finite-energy curve from $x$ to $y$ whose distance from $S$ is strictly greater than $a$. Hence
    $
    R_S(x,y)>a.
    $
    Since $x,y\in K_\rho$ were arbitrary,
    $
    R_S(K_\rho)\ge a.
    $
    Finally, letting $a\to R_S(K_r)^-$ yields
    $
    R_S(K_\rho)\ge R_S(K_r),
    $
    as required.
\end{proof}

Lemma \ref{lemma: feasibility_monotonicity} shows in particular that if $K_r$ is uniformly feasible for some $r>0$, then $K_\rho$ is uniformly feasible for every $\rho\ge r$. The following example shows that the converse is not generally true.

\begin{example}\label{ex: nonmonotone_uniform_feasibility}
    Let $(M,g)$ be a compact surface of revolution obtained by rotating a profile curve with two chambers of unequal size about its axis, as suggested in Figure~\ref{fig:chambers}. Let $S\subset M$ be the waist circle separating the large upper chamber from the smaller lower chamber. Then $S$ disconnects $M$ into two connected components, which we denote by $C_+$ and $C_-$.

    \begin{figure}
        \centering
        \includegraphics[width=0.98\linewidth]{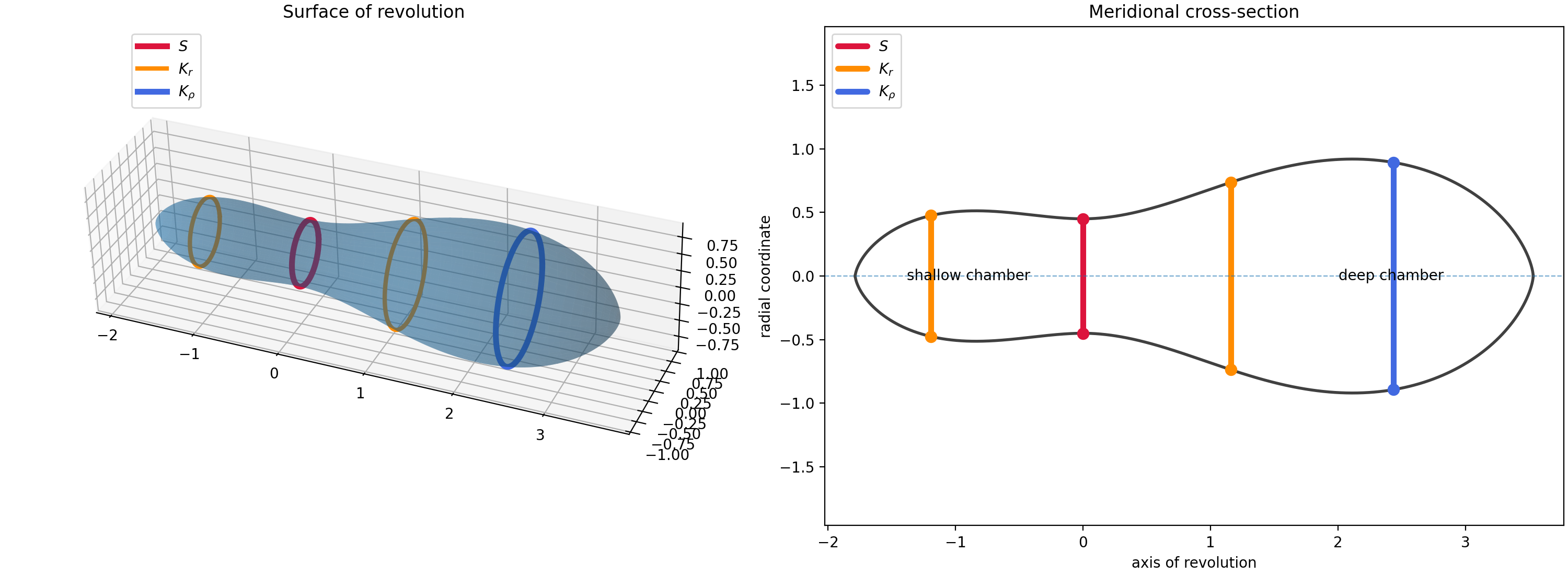}
        \caption{A depiction of the geometric set-up. The plot on the left gives the full 3D representation, while the right depicts a 2D cross-section. For sufficiently small $r>0$, the distance-level set $K_r$ has two connected components, each lying in one connected component of $M\setminus S$. Any curve connecting boundary data lying in separate components must cross $S$, so that $R_S(K_r)=0$. Conversely, for sufficiently large $\rho>0$, the level set $K_\rho$ lies in a single connected component of $M\setminus S$, and $R_S(K_\rho)>0$.}
        \label{fig:chambers}
    \end{figure}

    Define the chamber depths
    $$
    a:=\max_{x\in C_-}d_g(x,S),
    \qquad
    b:=\max_{x\in C_+}d_g(x,S),
    $$
    so that $0<a<b$. Thus, the lower chamber has maximal clearance $a$, while the upper chamber has strictly larger maximal clearance $b$. Now choose $r$ and $\rho$ so that
    $
    0<r<a<\rho<b.
    $

    Since $r<a$, the level set $K_r$ has two connected components, corresponding to $K_r\cap C_+$ and $K_r\cap C_-$. Choose points
    $$
    x_r\in K_r\cap C_+,
    \qquad
    y_r\in K_r\cap C_-.
    $$
    Any continuous curve joining $x_r$ to $y_r$ must cross $S$, since $S$ separates $C_+$ from $C_-$. Therefore no such curve can have positive clearance from $S$, and hence
    $
    R_S(x_r,y_r)=0.
    $
    It follows that
    $
    R_S(K_r)=0.
    $

    On the other hand, since $\rho>a$, the lower chamber contains no points at distance $\rho$ from $S$. Thus $K_\rho$ lies entirely in the upper chamber. By choosing $\rho$ to be a regular value of the distance function in the upper chamber, we may assume that $K_\rho$ is a connected parallel circle. Any two points of $K_\rho$ can then be joined by an arc of $K_\rho$ itself, and every point of this arc remains at distance exactly $\rho$ from $S$. Consequently,
    $
    R_S(K_\rho)=\rho>0.
    $
\end{example}

The preceding results show that uniform feasibility of a separating set depends on both the geometry and topology of the complement of the forbidden region. It is nevertheless possible to formulate sufficient topological conditions under which uniformly feasible separating sets exist arbitrarily far from a compact forbidden region.

We say that a non-compact manifold $M$ is \emph{connected at infinity} if, for every compact $K\subset M$, there exists a compact $L\supset K$ such that any two points of $M\setminus L$ can be connected by a curve contained in $M\setminus K$. Under the assumption that $(M,g)$ is complete, this property ensures that points sufficiently far from a compact forbidden region can be joined by curves which remain arbitrarily far from that region.

\begin{lemma}\label{lemma: feasibility_at_infinity}
    Suppose that $(M,g)$ is complete, non-compact, connected, and connected at infinity. Let $S\subset M$ be non-empty and compact. Then
    $
    R_S(K_\rho)\to +\infty$ as
    $\rho\to+\infty.
    $
\end{lemma}

\begin{proof}
    Since $S$ is compact and $(M,g)$ is complete,
    $\overline{B_\rho(S)}$ is compact for every
    $\rho>0$. Thus $B_\rho(S)$ is a non-empty,
    proper open subset of the connected manifold
    $M$, and hence $\partial B_\rho(S)\ne\emptyset$. Since $M$ is connected at infinity, there exists
    a compact set $L\supset\overline{B_r(S)}$
    such that any two points of $M\setminus L$
    can be joined by a piecewise smooth curve
    contained in $M\setminus\overline{B_r(S)}$.

    Since $L$ is compact, we may choose
    $\rho_0>r$ such that
    $L\subset B_{\rho_0}(S)$.
    Hence, for every $\rho\ge\rho_0$,
    $
        \partial B_\rho(S)\subset M\setminus L.
    $
    It follows that any two points
    $x,y\in\partial B_\rho(S)$ can be joined
    by a curve $\gamma$ satisfying
    $$
        \min_{t\in[0,T]}d_g(\gamma(t),S)>r.
    $$
    Consequently,
    $$
        R_S(\partial B_\rho(S))
        =
        \inf_{x,y\in\partial B_\rho(S)}R_S(x,y)
        \ge r
    $$
    for every $\rho\ge\rho_0$.
    Since $r>0$ was arbitrary, the result follows.
\end{proof}

By definition, $R_S(\partial B_\rho(S))\le\rho$ for all $\rho>0$. Hence, under the assumptions of Lemma \ref{lemma: feasibility_at_infinity}, we have
$$
R_S(\partial B_\rho(S))=O(\rho)
\qquad\text{as }\rho\to+\infty.
$$
On the other hand, if $\partial B_\rho(S)$ is connected, then
$
R_S(\partial B_\rho(S))=\rho.
$
Indeed, for every $0<r<\rho$, the connected set $\partial B_\rho(S)$ lies in a single path component of the open set $M \setminus \overline{B_\rho(S)}$. It follows that any two points of $\partial B_\rho(S)$ can be joined by a finite-energy path having clearance strictly greater than $r$. Letting $r \to\rho^-$ gives the desired equality.

\section{Variational Limit of Penalty Metrics}\label{sec: Gamma}

Section \ref{sec: obs_avoid_geo} concerned itself with the first objective (\textbf{OB1}) of the paper, i.e. to find sufficient conditions under which the length-minimizing geodesics of penalty metrics connecting boundary conditions in some given region $\mathcal{B} \subset M$ will avoid a given forbidden region $S \subset M$. We now consider the second objective (\textbf{OB2}).

\subsection{$\Gamma$-Convergence of Penalty Metric Energies}
We begin by recalling the notion of $\Gamma$-convergence which will be used throughout this section. We refer to \cite{Braides2002} for a more thorough treatment of $\Gamma$-convergence.

\begin{definition}\label{def: Gamma-conv}
    Let $F_n:X\to\overline{\R}$ be a sequence of functionals taking values in the extended real line. We say that $F_n$ \textbf{$\Gamma$-converges} to $F:X\to\overline{\R}$ (denoted by $\displaystyle F_n \overset{\Gamma}{\longrightarrow} F$) if the following conditions hold for every $q\in X$:
    \begin{enumerate}
        \item \textbf{($\Gamma$-liminf inequality)} If $q_n \to q$ in $X$, then
        $
        F[q]
        \le
        \displaystyle\liminf_{n\to\infty}F_n[q_n].
        $

        \item \textbf{(Recovery sequence)} There exists a sequence $q_n\to q$ in $X$, called a \emph{recovery sequence} for $q$, such that
        $
        F[q]
        =
        \displaystyle\lim_{n\to\infty}F_n[q_n].
        $
    \end{enumerate}
\end{definition}

The aim of this section is to identify the $\Gamma$-limit of the energy functionals of penalty metrics, and determine in what contexts the minimizers of this $\Gamma$-limit align with those of the optimization problem \eqref{eq: optimal control problem}. 
\begin{remark}
    A related variational problem arises in the approximation of subriemannian geometries by Riemannian metrics \cite{LeDonne2025,Lawrence2026}. In this setting, one considers families of metrics of the form
    $$g_\tau=g+\tau^2\sum_{i=1}^k\mu_i\otimes\mu_i,$$
    where $\mu_1,\dots,\mu_k\in\Omega^1(M)$ are one-forms whose common kernel defines a distribution $\mathcal D\subset TM$, typically assumed to be bracket-generating. As $\tau\to\infty$, the corresponding energy functionals $\Gamma$-converge to
    $$
        E_{\mathcal D}[q]=
        \begin{cases}
            E_g[q], & \dot q(t)\in\mathcal D_{q(t)} \text{ for a.e. }t\in[0,T],\\
            +\infty, & \text{otherwise}.
        \end{cases}
    $$
    Although these metrics resemble the penalty metrics considered here, the underlying variational problems are fundamentally different. Even when $k=1$ and $\mu_1=df$, the rescaling imposes a limiting constraint on admissible velocities, requiring trajectories to remain tangent to $\ker df$. In contrast, we consider families of exact metric updates $df_\tau\otimes df_\tau$, whose distortion may concentrate in shrinking neighborhoods of a forbidden region $S$. More concretely, the above subriemannian convergence \emph{fixes} the penalties and achieves convergence through rescaling, whereas our approach modifies the penalties in non-trivial, localized fashions. 
\end{remark}

Throughout this section, we will assume that $X$ is equipped with the strong $H^1$ topology, and that $\Omega$ is equipped with the corresponding subspace topology. Consider the functional $E^\ast:X\to\overline{\R}$ defined by
\begin{equation}\label{eq: L barrier}
    E^\ast[q]
    :=
    \begin{cases}
        E_g[q], & q\in \overline{\Omega},\\
        +\infty, & \text{otherwise},
    \end{cases}
\end{equation}
where the closure is taken with respect to the topology on $X$. Since the energy functional $E_g$ is continuous in the strong
$H^1$ topology, we have
$$
\inf_{q\in\Omega}E_g[q]
=
\inf_{q\in \overline{\Omega}}E_g[q]
=
\inf_{q\in X}E^\ast[q].
$$
More generally, taking the closure of $\Omega$ preserves the
infimum whenever $E_g$ is upper semicontinuous in the
underlying topology. However, $E_g$ is not upper
semicontinuous with respect to other standard topologies
on $X$, such as the weak $H^1$ topology or the topology
of uniform convergence. In these topologies, taking the
closure may strictly decrease the infimum, which is why we have chosen the strong $H^1$ topology. 

We now state the main $\Gamma$-convergence
result.

\begin{theorem}[$\Gamma$-convergence of penalty metric energies]\label{thm: Gamma_convergence}
    Let $(M,g)$ be a complete Riemannian manifold,
    and let $q_0, q_T \in M$ and $S\subset M$ be a closed and nonempty subset such that $R_S(q_0, q_T) > 0$. Let
    $(f_\tau)_{\tau\in\mathcal I}$ be a uniform
    avoidance family adapted to $S$, with $\tau: (0, \infty) \to \mathcal{I}$ as in \eqref{eq: uniform_avoidance}. Let $r_n \to 0^+$, and define $f_n := f_{\tau(r_n)}$,
    $g_n = g + df_{n} \otimes df_{n},$ and $E_n := E_{g_n}$. 
    Then, $
    \displaystyle E_n\overset{\Gamma}{\longrightarrow}E^\ast
    $.
\end{theorem}

\begin{proof}
    Fix $q \in X$ and let $(q_n)_{n \in \N} \subset X$ converge to $q$ in the strong $H^1$ topology. If $q \in \overline{\Omega}$, then, since the energy functional of a Riemannian metric is continuous in the strong $H^1$ topology, and $g \le g_n$ for all $n \in \N$,
    $$E^\ast[q] = E_g[q] = \lim_{n \to \infty} E_g[q_n] \le \liminf_{n \to \infty} E_n[q_n].$$
    On the other hand, suppose that $q\notin\overline{\Omega}$, so that $\overline E^\ast[q]=+\infty$. Then it must be the case that $q_n\notin\Omega$ for all sufficiently large $n$. Consequently, there exists a sequence of times $t_n\in(0,T)$ such that $q_n(t_n)\in S$ for all sufficiently large $n$. Fix some $0<r<R_S(q_0,q_T)$, and define
    $$
    A_n
    :=
    \inf_{z\in S}
    \inf_{w\in M\setminus B_r(S)}
    |f_n(z)-f_n(w)|.
    $$
    By the barrier blow-up property, $A_n\to+\infty$. Moreover, since $R_S(q_0,q_T)>r$, we have $q_0\in M\setminus B_r(S)$. Consequently,
    $$
    |f_n(q_n(t_n))-f_n(q_0)|\ge A_n
    $$
    for all sufficiently large $n$. Using the definition of the penalty energy, the fundamental theorem of calculus, and the Cauchy--Schwarz inequality, we obtain
    \begin{align*}
        E_n[q_n]
        &=
        E_g[q_n]
        +
        \frac12\int_0^T
        |df_n(\dot{q}_n(t))|^2dt
        \ge
        \frac12\int_0^{t_n}
        \left|\frac{d}{dt}f_n(q_n(t))\right|^2 dt\
        \ge
        \frac{1}{2t_n}
        \left|
        \int_0^{t_n}
        \frac{d}{dt}f_n(q_n(t))dt
        \right|^2 \\
        &=
        \frac{1}{2t_n}
        |f_n(q_n(t_n))-f_n(q_0)|^2\
        \ge
        \frac{A_n^2}{2t_n} \ge \frac{A_n^2}{2T}
        \longrightarrow+\infty.
    \end{align*}
    Hence the $\Gamma$-liminf condition holds. 

    We now handle the recovery sequences. Suppose first that $q \in X \setminus \overline{\Omega}$. Then $E^\ast[q] = +\infty$, and hence it is trivially the case that
    $$E^\ast[q] \ge \limsup_{n \to \infty} E[q_n]$$
    for any sequence $(q_n)_{n \in \N} \subset X$ converging to $q$. Combining with the $\Gamma$-liminf inequality gives the desired result. If instead $q \in \overline{\Omega}$, then there exists a sequence $(q_k)_{k \in \N} \subset \Omega$ such that $q_k \to q$ in the strong $H^1$ topology. Since $r_n \to 0^+$, $\alpha(r_n) \to 0^+$, and $c_S[q_k] > 0$ for all $k \in \N$, there exists some increasing sequence $N_k \in \N$ such that
    $$r_n < c_S[q_k], \qquad \alpha(r_n) \le \frac{1}{k}, \qquad \forall n \ge N_k, \, \, \forall k \in \N.$$
    We define 
    $$k_n := \max\{k \in \N \ \vert \ n \ge N_k\}, \qquad \forall n \ge N_1$$
    and set $q_n := q_{k_n}$ for all $n \ge N_1$. With this selection,
    $$r_n < c_S[q_n], \qquad \alpha(r_n) \le \frac{1}{k_n}, \qquad \forall n \ge N_1.$$
    Moreover, since $q_k \to q$ in $X$, and $k_n \to \infty$ as $n \to \infty$, we have $q_n \to q$ as $n \to \infty$. Finally,
    \begin{align*}
        E_g[q_n] &\le E_n[q_n] = E_g[q_n] + \frac12 \int_0^T |df_n(\dot{q}_n)|^2 dt \le E_g[q_n] + \frac12 \int_0^T \|\grad_g f_n(q_n)\|^2_g \|\dot{q}_n\|^2_g dt \\
        &\le \left(1 + \sup_{x \in M \setminus B_{r_n}(S)} \|\grad_g f_n(x)\|^2\right)E_g[q_n] \\
        &\le \left(1 + \frac{1}{k_n^2}\right)E_g[q_n],
    \end{align*}
    Taking the limit as $n \to \infty$, we find that
    $$\lim_{n \to \infty} E_n[q_n] = \lim_{n \to \infty} E_g[q_n] = E_g[q] =E^\ast[q],$$
    so that $q_n$ is a recovery sequence for $q$. Hence, $E_n \overset{\Gamma}{\to} E^\ast$. 
\end{proof}

Our primary motivation for considering $\Gamma$-convergence as the relevant notion of convergence within objective (\textbf{OB2}) is due to the following property, which says that convergent sequences of minimizers of functionals converge to minimizers of the $\Gamma$-limit of the functionals.

\begin{lemma}[Convergence of minimizers under $\Gamma$-convergence]\label{lemma: Gamma-conv minimizers}
Let $F_n: X \to \overline{\R}$ be a sequence of functionals and $q_n \in X$ be a minimizer of $F_n$ for all $n \in \N$. If $F_n \displaystyle \overset{\Gamma}{\longrightarrow} F$ and $q_n \to q$ in the topology of $X$, then
$$F[q] = \inf_{x \in X} F[x].$$
\end{lemma}

Lemma \ref{lemma: Gamma-conv minimizers} together with Theorem \ref{thm: Gamma_convergence} imply that if $(q_n)_{n \in \N}$ is a sequence of length-minimizing geodesics of the penalty metrics $g_n$ (as in Theorem \ref{thm: Gamma_convergence}), and $q_n \to q$ in the strong $H^1$ topology, then $q$ is a minimizer of $E^\ast$. 
The result does not by itself establish the existence of such convergent sequences of minimizers, nor does it imply that every minimizer of $E^\ast$ is realized in such a way. We now show that convergence does generically occur both in the weak $H^1$ topology and in the topology of uniform convergence, and characterize exactly when convergence occurs in the strong $H^1$ topology as well. Before doing this, we introduce the \emph{weak avoidance domain}
$$\Omega_{\mathrm{wk}} = \{q \in X \ \vert \ q([0,T]) \cap \mathrm{int}(S) = \emptyset\},$$
and say that a curve $q \in \Omega_{\mathrm{wk}}$ \emph{weakly avoids} the forbidden region $S$. In particular, weakly avoiding curves are permitted to intersect the boundary of $S$, but not to enter its interior. It is easily seen that $\overline{\Omega} \subseteq \Omega_{\mathrm{wk}}$, and, in the special case where $\mathrm{int}(S) = \emptyset$ (such as for an embedded hypersurface), we have $\Omega_{\mathrm{wk}} = X$.

\begin{theorem}[Convergence of minimizing penalty metric geodesics]\label{thm: convergence_of_minimizers}
    Let $(M,g)$ be a complete Riemannian manifold,
    and let $q_0,q_T\in M$ and $S\subset M$ be a
    nonempty closed set with $R_S(q_0,q_T)>0$.
    Let $(f_\tau)_{\tau\in\mathcal I}$ be a uniform
    avoidance family adapted to $S$, and let
    $r_n\to0^+$. Define
    $$
        f_n=f_{\tau(r_n)},\qquad
        g_n=g+df_n\otimes df_n,\qquad
        E_n=E_{g_n}.
    $$
    Let $(q_n)_{n \in \N}$ be a sequence of constant-speed,
    length-minimizing $g_n$-geodesics joining
    $q_0$ to $q_T$.
    Then,
    \begin{enumerate}
        \item $\displaystyle \lim_{n\to\infty}E_n[q_n]
        =
        \lim_{n\to\infty}E_g[q_n]
        = \inf_{\gamma\in\Omega}
        E_g[\gamma]$.
        \item $(q_n)$ admits a subsequence $(q_{n_k})$ converging uniformly and weakly in $H^1$ to some $q \in \Omega_{\mathrm{wk}}$.
        \item For any such subsequence, $q_{n_k} \to q$ strongly in $H^1$ if and only if $q \in \overline{\Omega}$. In such a case, $E_g[q] = \displaystyle \min_{\gamma \in \Omega} E_g[\gamma]$. 
    \end{enumerate}
\end{theorem}

\begin{proof}
    Let $\gamma \in \Omega$. Since $(f_\tau)$ is a uniform avoidance family, and $r_n \to 0^+$ as $n \to \infty$, it follows that
    $$\sup_{t \in [0,T]} \|\grad_g f_n(\gamma(t))\|_g \le \sup_{x \in M \setminus B_{r_n}(S)} \|\grad_g f_n(x)\|_g \le \alpha(r_n) \to 0$$
    as $n \to \infty$. Hence,
    $$E_g[\gamma] \le E_n[\gamma] = E_g[\gamma] + \frac12 \int_0^T |\langle \grad_g f_n(\gamma(t)), \dot{\gamma}(t)\rangle|^2dt \to E_g[\gamma],$$
    so that $E_n[\gamma] \to E_g[\gamma]$ as $n \to \infty$. On the other hand, since $q_n$ is a $g_n$-length minimizing geodesic (and hence a constant-speed energy minimizer), and $q_n \in \Omega$ for sufficiently large $n$, we have
    $$\inf_{x \in \Omega} E_g[x] \le E_g[q_n] \le E _{n}[q_n] \le E_n[\gamma],$$ 
    for sufficiently large $n \in \N$. Taking the limit inferior/superior as $n \to \infty$, and the infimum over all $\gamma \in \Omega$, we find that
    $$\inf_{x \in \Omega} E_g[x] = \liminf_{n \to \infty} E_g[q_n] = \liminf_{n \to \infty} E_n[q_n] \le \limsup_{n \to \infty} E_n[q_n] = \inf_{x \in \Omega} E_g[x],$$
    from which the first conclusion follows. 

    Since $E_n[q_n]$ converges, the sequence is bounded, and therefore $(q_n)_{n \in \N}$ is bounded in $H^1$, and there exists some subsequence (also denote by $(q_n)_{n \in \N}$ for convenience) and some $q \in X$ such that $q_n \rightharpoonup q$. Moreover,
    $$q_n([0,T]) \cap S = \emptyset \quad \implies \quad q([0,T]) \cap \mathrm{int}(S) = \emptyset,$$
    so that $q \in \Omega_{\mathrm{wk}}$. Additionally, for all $0 \le s \le t \le T$, we have
    \begin{align*}
        d_g(q_n(t), q_n(s)) &\le \int_s^t \|\dot{q}_n(z)\|_gdz \le \int_s^t \|\dot{q}_n(z)\|_{g_n}dz \le \sqrt{2|t-s|} \left(\int_s^t \|\dot{q}_n(z)\|^2_{g_n} \right)^{1/2} \\
        &\le \sqrt{2E_n[\gamma]|t-s|},
    \end{align*}
    from which it follows that $(q_n)$ is uniformly bounded, and equicontinuous. The Arzelà--Ascoli Theorem then implies that $q_n \to q$ uniformly. 
    
    Finally, suppose that $q \in \overline{\Omega}$, so that $E^\ast[q] = E_g[q]$. since $E_n \displaystyle \overset{\Gamma}{\longrightarrow} E^\ast$, there exists some recovery sequence $(\gamma_n)_{n\in \N} \subset \overline{\Omega}$ such that $\gamma_n \to q$ in the strong $H^1$ topology. In particular, $E_n[\gamma_n] \to E^\ast[q]$. Since the energy function $E_g$ is lower semicontinuous with respect to the weak $H^1$ topology,
    \begin{align*}
        E_g[q] &\le \liminf_{n \to \infty} E_g[q_n] \le \liminf_{n \to \infty} E_n[q_n] \le \limsup_{n \to \infty} E_n[q_n] \le \lim_{n \to \infty} E_n[\gamma_n] = E_g[q].
    \end{align*}
   Therefore, all of the inequalities are equalities, and in particular, 
    $$\lim_{n \to \infty} E_n[q_n] = E_g[q],$$
     so that $q_n \to q$ in the strong $H^1$ topology. Lemma \ref{lemma: Gamma-conv minimizers} then implies that $q$ is a minimizer of $E^\ast$. Conversely, if $q \in \Omega_{\mathrm{wk}} \setminus \overline{\Omega}$, then $E^\ast[q] = +\infty$. But we already showed that $\displaystyle \lim_{n \to \infty} E_n[q_n] =  \inf_{\gamma \in \Omega} E_g[\gamma]$, which is bounded by feasibility, so that $q_n$ cannot converge strongly to $q$ in $H^1$.
\end{proof}

We obtain the following immediate consequence of Theorem
\ref{thm: convergence_of_minimizers} regarding the convergence of the Riemannian distance functions $d_{g_n}$.

\begin{corollary}[Pointwise convergence of penalty distance functions]
    Let $(g_n)$ be a sequence of penalty metrics as in
    Theorem \ref{thm: convergence_of_minimizers}, and let $\iota: M \setminus S \to M$ denote inclusion, and $g_S := \iota^\ast g$ be the induced Riemannian metric on $M \setminus S$. Then,
    $$\lim_{n \to \infty} d_{g_n}(x,y) = d_{g_S}(x,y)$$
    for all $x,y$ belonging to the same connected component of $M \setminus S$.
\end{corollary}

\begin{proof}
    Fix $x,y$ in the same connected component of $M \setminus S$. Then $R_S(x,y)>0$, so Theorem
    \ref{thm: convergence_of_minimizers} applies.
    Let $q_n:[0,T]\to M$ be a constant-speed
    length-minimizing geodesic of $g_n$ connecting $x$ and $y$. Then,
    \begin{align*}
        d_{g_n}(x,y)
        &= L_{g_n}[q_n]
        = \sqrt{2T E_n[q_n]} \to \sqrt{2T\inf_{\gamma\in\Omega}E_g[\gamma]}
        = d_{g_S}(x,y).
    \end{align*}
    Since $x$ and $y$ were arbitrary, the conclusion follows. 
\end{proof}

A complete treatment of the convergence of the metric spaces $(M,d_{g_n})$ in the pointed Gromov--Hausdorff sense is beyond the scope of this paper, and is left to future work.

\subsection{Sufficient Conditions for Strong $H^1$ Convergence of Minimizers}
In the previous section, we saw that $\displaystyle E_n \overset{\Gamma}{\longrightarrow} E^\ast$ for generic closed forbidden regions $S \subset M$ and uniformly avoiding families of penalty metrics. Moreover, along any sequence $(q_n)$ of $g_n$-length minimizing geodesics, we have $E_n[q_n] \to \displaystyle \inf_{\gamma \in \Omega} E_g[q]$, and such sequences admit subsequences which converge both uniformly and weakly in $H^1$ to some $q \in \Omega_{\mathrm{wk}}$. However, it is not generally the case that $E_g[q] = \displaystyle \inf_{\gamma \in \Omega} E_g[q]$. A necessary and sufficient condition for this to occur is that $q \in \overline{\Omega}$. In this section, we provide sufficient conditions for such an inclusion to occur. The first is an immediate corollary to Theorem \ref{thm: convergence_of_minimizers}.

\begin{corollary}\label{cor: strong_convergence_of_minimizers}
    Let $(M,g)$ be a complete Riemannian manifold,
    and let $q_0,q_T\in M$ and $S\subset M$ be a
    nonempty closed set with $R_S(q_0,q_T)>0$ and $\overline{\Omega} = \Omega_{\mathrm{wk}}$.
    Let $(f_\tau)_{\tau\in\mathcal I}$ be a uniform
    avoidance family adapted to $S$, and let
    $r_n\to0^+$. Define
    $$
        f_n=f_{\tau(r_n)},\qquad
        g_n=g+df_n\otimes df_n,\qquad
        E_n=E_{g_n}.
    $$
    Let $(q_n)_{n \in \N}$ be a sequence of constant-speed,
    length-minimizing $g_n$-geodesics joining
    $q_0$ to $q_T$.
    Then, $(q_n)$ admits a subsequence $(q_{n_k})$ converging strongly in $H^1$ to some $q \in \overline{\Omega}$, and 
    $$\lim_{n \to \infty} E_n[q_n] = \lim_{n \to \infty} E_g[q_n] = E_g[q] = \displaystyle \min_{\gamma \in \Omega} E_g[\gamma].$$
\end{corollary}

The condition $\Omega = \Omega_{\mathrm{wk}}$ is a topological condition on infinite-dimensional subspaces of the Hilbert manifold $X_{q_0, q_T}$. Intuitively, it says that any weakly avoiding curve can be approximated arbitrarily well (in the sense of the strong $H^1$ topology) by avoiding curves. In Example \ref{ex: Gamma_counterexample}, we will show that this condition is only sufficient, and not necessary. First, we seek a sufficient regularity condition on $S$ which guarantees $\Omega = \Omega_{\mathrm{wk}}$, which will help in later computations. 

For motivation, we observe that if $\partial S$ were a $C^2$ hypersurface bounding a closed region, then there would exist a $C^1$ outward-facing unit normal vector field on $\partial S$. In a neighborhood of any compact subset of the boundary, this field could be extended to a compactly supported $C^1$ vector field $V\in\mathfrak{X}(M)$. Its flow could then be used to construct avoiding approximations of admissible curves, with convergence in the strong $H^1$ topology. Such a construction, as it happens, can be adapted with considerably less regularity. Motivated by \cite{Lipschitz-domains}, we will consider \emph{closed locally strongly Lipschitz domains} $S$. This means that $S$ is closed, and for every $p\in\partial S$, there exists a smooth coordinate chart $(U,(q^1,\ldots,q^n))$ and a locally Lipschitz function $h:\mathbb R^{n-1}\to\mathbb R$ such that, in these coordinates,
$$
S\cap U
=
\left\{
q\in U\ \middle|
q^n\ge h(q^1,\ldots,q^{n-1})
\right\}.
$$
The importance of this assumption is given by the following lemma, which was proven in Lemma 4.4 of \cite{Lipschitz-domains} in a slightly different, but equivalent, way. 

\begin{lemma}
\label{lemma: outward_deformation}
    Let $S\subset M$ be a closed locally strongly Lipschitz domain. Then, for every compact set $K\subset M$, there exists a smooth, compactly supported vector field $V\in\mathfrak{X}(M)$ whose flow $\varphi_t$ satisfies
    $$
    \varphi_t(K\setminus\mathrm{int}(S))
    \subset M\setminus S
    $$
    for all sufficiently small $t>0$. Moreover,
    $
    \varphi_t\to\mathrm{id}
    $
    in the $C^1$ topology on compact subsets of $M$ as $t\to0^+$.
\end{lemma}





This leads directly to the following consequence.

\begin{theorem}\label{thm: strongly_Lipschitz}
    Fix $q_0, q_T \in M$ and $S \subset M$ such that $R_S(q_0, q_T) > 0$. If $S$ is a closed locally strongly Lipschitz domain, then $\overline{\Omega} = \Omega_{\mathrm{wk}}$. 
\end{theorem}

\begin{proof}
    Let $q \in \Omega_{\mathrm{wk}}$. If $q \in \Omega$, then we are done. Otherwise, $q$ must intersect $S$. Fix some $0 < r < R_S(q_0, q_T)$. Let $V$ be a smooth, compactly supported vector field transversal to $\partial S$ as in Lemma \ref{lemma: outward_deformation}. By multiplying by an appropriate bump function, we may suppose without loss of generality that $\mathrm{supp}(V) \subset B_r(S)$. Let $\varphi_t$ denote the time-$t$ flow of $V$, and consider the compact subset $K = q([0, T])$. For sufficiently large $n \in \N$, we consider the sequence of curves
    $$q_n(t) = \varphi_{1/n} \circ q(t).$$
    Since $\varphi_t: M \to M$ is smooth for sufficiently small $t > 0$, and $q \in H^1([0,T], M)$, we have $q_n \in H^1([0,T], M)$ for sufficiently large $n \in \N$. Moreover, $r < \min\{d_g(q_0, S), \, d_g(q_T, S)\}$, that $q_n(0) = q_0$ and $q_n(T) = q_T$ for sufficiently large $n \in \N$. Hence $q_n \in X$ for sufficiently large $n \in \N$. Next, by construction, 
    $$\varphi_{1/n}(q([0,T]) \setminus \mathrm{int}(S)) = \varphi_{1/n}(q([0,T])) \subset M \setminus S$$
    for sufficiently large $n \in \N$, from which it follows that $q_n \in \Omega$ for sufficiently large $n \in \N$. 

    Finally, since $\varphi_{1/n}\to\mathrm{id}$ in the $C^1$ topology
    on a neighborhood of $K=q([0,T])$,
    it follows from the chain rule that
    $$
        q_n=\varphi_{1/n}\circ q
        \to q
    $$
    in the strong $H^1$ topology, so that
    $q\in\overline{\Omega}$.
    Since $q\in\Omega_{\mathrm{wk}}$ was
    arbitrary, the result follows.
\end{proof}

Many domains which are not themselves closed locally strongly Lipschitz domains can be \emph{enlarged} into closed locally strongly Lipschitz domains without changing the underlying optimization problem in question. In what follows, we temporarily adopt the notation $\Omega(S)$ for our avoidance domain in order to track the forbidden region in question.

\begin{lemma}[Obstacle Enlargement]\label{lemma: obstacle_enlargement}
    Fix $q_0,q_T\in M$ and a closed subset $S\subset M$ such that $R_S(q_0,q_T)>0$. Let $f_n$, $g_n$, and $E_n$ be as in Theorem \ref{thm: convergence_of_minimizers}. Suppose that $K\subset M$ is a closed subset such that $R_{S\cup K}(q_0,q_T)>0$, and define
    $$
        \mathcal P_\delta
        =
        \big\{
            \gamma\in\Omega(S)
            \ \big|\
            \max_{t\in[0,T]}
            d_g\bigl(\gamma(t),M\setminus\mathrm{int}(S\cup K)\bigr)
            \ge\delta
        \big\}.
    $$
    Let $(q_n)_{n\in\N}$ be a sequence of constant-speed, length-minimizing $g_n$-geodesics joining $q_0$ to $q_T$. If
    $$
        \inf_{\gamma\in\mathcal P_\delta}E_g[\gamma]
        >
        \inf_{\gamma\in\Omega(S)}E_g[\gamma],
        \qquad\forall\delta>0,
    $$
    then:
    \begin{enumerate}
        \item Every subsequence of $(q_n)$ converging uniformly and weakly in $H^1$ has its limit in $\Omega_{\mathrm{wk}}(S\cup K)$.
        
        \item If, additionally, $S\cup K$ is a closed locally strongly Lipschitz domain, then every such subsequence converges strongly in $H^1$ to a minimizer of $E_g$ over $\overline{\Omega(S\cup K)}$. Moreover,
        $$
            \inf_{\gamma\in\Omega(S\cup K)}E_g[\gamma]
            =
            \inf_{\gamma\in\Omega(S)}E_g[\gamma].
        $$
    \end{enumerate}
\end{lemma}

\begin{proof}
    By Theorem \ref{thm: convergence_of_minimizers}, we have $q_n\in\Omega(S)$ for all sufficiently large $n$, and
    $\displaystyle\lim_{n\to\infty}E_g[q_n]=\inf_{\gamma\in\Omega(S)}E_g[\gamma]$.
    By assumption, for every $\delta>0$, it follows that $\displaystyle E_g[q_n]<\inf_{\gamma\in\mathcal P_\delta}E_g[\gamma]$ for all sufficiently large $n$, and hence $q_n\notin\mathcal P_\delta$.

    Now let $(q_{n_k})$ be any subsequence converging uniformly and weakly in $H^1$ to some $q\in X$. Suppose that $q(t_0)\in\mathrm{int}(S\cup K)$ for some $t_0\in[0,T]$, and choose
    $$\delta=\frac12 d_g(q(t_0),M\setminus\mathrm{int}(S\cup K))>0.$$
    Since $q_{n_k}\to q$ uniformly, we have
    $d_g(q_{n_k}(t_0),M\setminus\mathrm{int}(S\cup K))\ge\delta$
    for sufficiently large $k$, implying that $q_{n_k}\in\mathcal P_\delta$. This contradicts the preceding argument, so $q\in\Omega_{\mathrm{wk}}(S\cup K)$.

    Suppose additionally that $S\cup K$ is a closed locally strongly Lipschitz domain. Then
    $\Omega_{\mathrm{wk}}(S\cup K)=\overline{\Omega(S\cup K)}$, and therefore $q\in\overline{\Omega(S\cup K)}$.
    Since $\Omega(S\cup K)\subseteq\Omega(S)$, continuity of $E_g$ in the strong $H^1$ topology and weak lower semicontinuity yield
    \begin{align*}
        \inf_{\gamma\in\Omega(S)}E_g[\gamma]
        &\le \inf_{\gamma\in\Omega(S\cup K)}E_g[\gamma]
        =\inf_{\gamma\in\overline{\Omega(S\cup K)}}E_g[\gamma]
        \le E_g[q]
        \le\liminf_{k\to\infty}E_g[q_{n_k}] =\inf_{\gamma\in\Omega(S)}E_g[\gamma].
    \end{align*}
    Thus all inequalities are equal, proving the equality of the optimal values and that $q$ minimizes $E_g$ over $\overline{\Omega(S\cup K)}$. In particular, $E_g[q_{n_k}]\to E_g[q]$. Together with weak $H^1$ convergence, this implies $q_{n_k}\to q$ strongly in $H^1$.
\end{proof}

We now use obstacle enlargement to show that $\Omega = \Omega_{\mathrm{wk}}$ is a sufficient, but not necessary, condition for the strong $H^1$ convergence of minimizers to a minimizer of $E_g$ over $\Omega$.

\begin{example}\label{ex: Gamma_counterexample}
    Consider $\R^2$ equipped with the standard Euclidean metric, and let $T=1$, $q_0=(-2,0)$, and $q_1=(2,0)$. We take the point obstacles $p_1=(0,-1)$ and $p_2=(0,1)$, and define the forbidden region
    $$S=\overline{B}_1(p_1)\cup\overline{B}_1(p_2).$$
    Figure \ref{fig: example_multi_obs} shows the basic set-up.

\begin{figure}[h]
    \centering
    \begin{tikzpicture}[scale=1.8]
        \filldraw[fill=blue!40, draw=blue!60!black, opacity=0.25]
            (-1,-1) rectangle (1,1);

        \fill[gray!20] (0,-1) circle (1);
        \fill[gray!20] (0,1) circle (1);

        \draw[->] (-2.5,0) -- (2.5,0) node[right] {$x$};
        \draw[->] (0,-2.3) -- (0,2.3) node[above] {$y$};

        \draw (0,-1) circle (1);
        \draw (0,1) circle (1);

        \fill (-2,0) circle (1pt) node[below] {$q_0$};
        \fill (2,0) circle (1pt) node[below] {$q_1$};
        \fill (0,-1) circle (1pt) node[right] {$p_1$};
        \fill (0,1) circle (1pt) node[right] {$p_2$};

        \draw[->,thick] (-2,0) -- (-1,0);
        \draw[->,thick] (-1,0) -- (0,0);
        \draw[->,thick] (0,0) -- (1,0);
        \draw[->,thick] (1,0) -- (2,0);
        \fill (0,0) circle (1pt);

        \node at (1,0.2) {$q(t)$};
        \node[blue!60!black] at (-0.72,0.1) {$K$};
    \end{tikzpicture}
    \caption{Two closed disks meeting tangentially at the origin. The Euclidean length-minimizing geodesic connecting $q_0$ to $q_1$ touches the forbidden region at the origin without entering its interior. However, it cannot be uniformly approximated by curves which avoid $S$. The convex hull $\mathrm{conv}(S)$ is obtained by taking the union of $S$ with the square $K = [-1,1] \times [-1,1]$. The area $K \setminus S$ is shaded in blue in the figure.}
    \label{fig: example_multi_obs}
\end{figure}
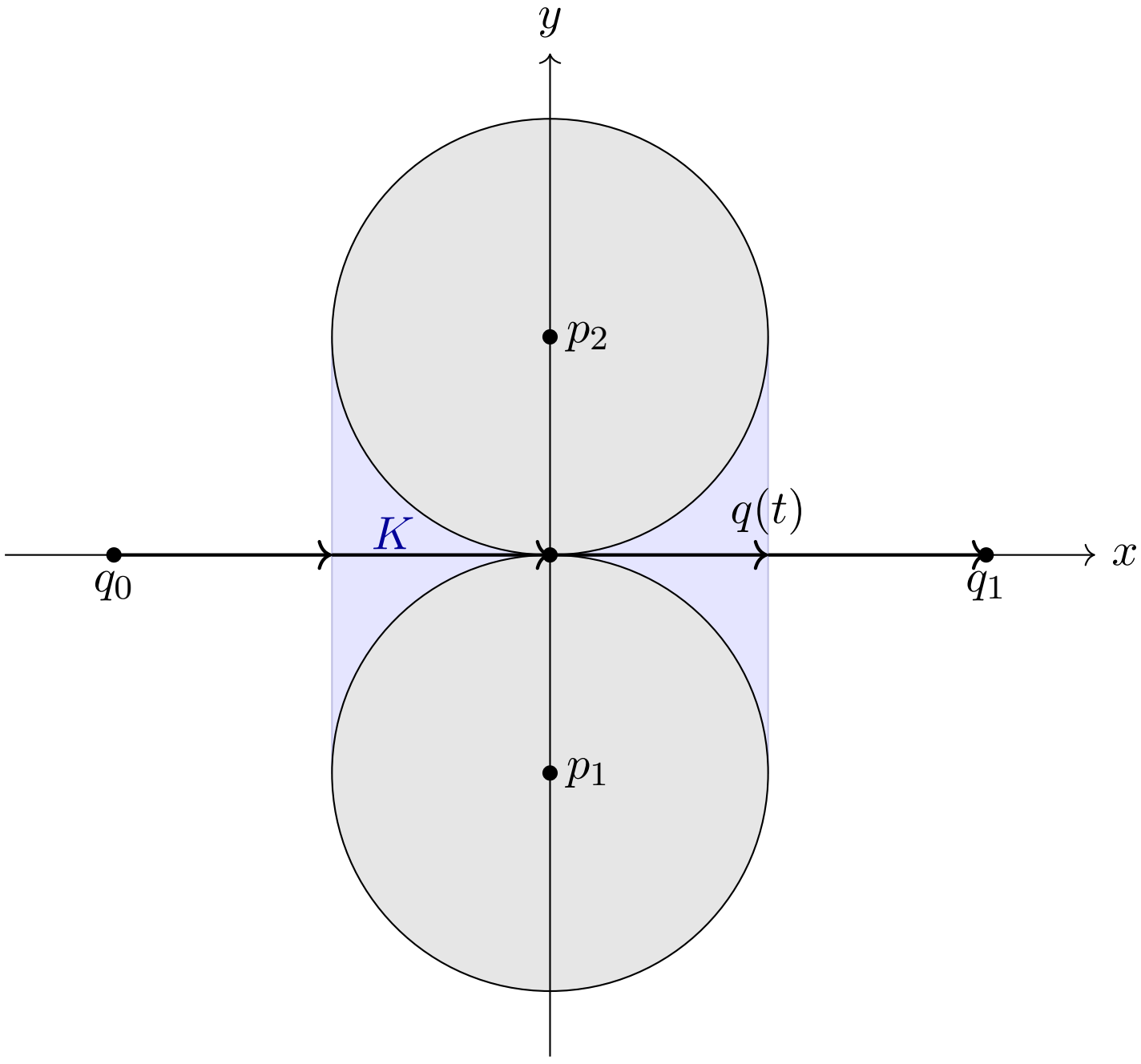

    The set $S$ is compact, and the avoidance problem is  feasible, since the two endpoints can be connected by a curve passing above or below the disks. Consider the Euclidean geodesic
    $$
    q(t)=(-2+4t,0).
    $$
    It satisfies $q(0)=q_0$, $q(1)=q_1$, and
    $
    q([0,1])\cap S=\{(0,0)\}\subset\partial S.
    $
    Consequently, $q([0,T]) \cap \mathrm{int}(S) = \emptyset$, so that $q\in\Omega_{\mathrm{wk}}$. However, it is clear that any curve $\gamma \in \Omega$ must either pass entirely above or below $S$, so that 
    $$\max_{t \in [0,1]} d_g(q(t), \gamma(t)) > 2.$$
    In particular, there is no sequence of curves $q_n \in \Omega$ converging uniformly to $q$, and therefore no such sequence can converge to $q$ in the strong $H^1$ topology. By definition, $q \notin \overline{\Omega}$, so that $\overline{\Omega} \ne \Omega_{\mathrm{wk}}$.

    Now suppose that $(f_\tau)_{\tau \in \mathcal{I}}$ is a uniformly avoiding family of functions adapted to $S$, and extract a sequence $(f_n)_{n \in \N}$ as in Theorem \ref{thm: convergence_of_minimizers}. Consider the convex hull $\mathrm{conv}(S) = S \cup K$, where $K = [-1, 1] \times [-1,1]$. It is clear that $\mathrm{conv}(S)$ is a locally strongly Lipschitz domain. Define
    $$\mathcal{P}_\delta = \big\{ \gamma \in \Omega(S) \ \vert \ \max_{t \in [0,T]} d_g(\gamma(t), \ \R^2 \setminus \mathrm{int}(S \cup K)) \ge \delta \},$$
    and fix some $\delta > 0$ and $\gamma \in \mathcal{P}_\delta$. Consider the map
    $\pi: \R^2 \setminus S \to \R^2 \setminus S$ given by
    $$\pi(x,y) = \begin{cases}
        (-1, y), &(x,y) \in \mathrm{conv}(S)\setminus S, \ x < 0 \\
        (1, y), &(x,y) \in \mathrm{conv}(S) \setminus S, \ x > 0, \\
        (x,y), & \text{otherwise}
    \end{cases}.$$
    That is, $\pi$ orthogonally projects the inner ``pockets" $\mathrm{conv}(S) \setminus S$ onto the union of the lines $x=-1$ and $x=1$. 
    The map $\pi$ is locally Lipschitz, and equals the identity outside $\mathrm{conv}(S)$. Moreover, $\pi\circ\gamma\in\Omega(S)$ for every $\gamma\in\Omega(S)$. Writing $\gamma(t)=(x(t),y(t))$ and $U=\mathrm{int}(\mathrm{conv}(S))\setminus S$, we have
    \begin{align*}
        E_g[\gamma]
        &= E_g[\pi\circ\gamma]
        +\frac12\int_{\gamma^{-1}(U)}\dot{x}(t)^2dt.
    \end{align*}

    Since $\gamma\in\mathcal P_\delta$, there exists some $t_\ast\in(0,T)$ such that
    $d_g(\gamma(t_\ast),\R^2\setminus\mathrm{int}(S\cup K))\ge\delta$.
    Let $(t_1,t_2)\subset(0,T)$ be the maximal interval containing $t_\ast$ on which $\gamma$ remains in $\mathrm{int}(K)$. Since $\gamma$ avoids $S$, this interval is contained in one of the two connected components of $\mathrm{int}(K)\setminus S$. In particular, there exists some $\sigma\in\{-1,1\}$ such that $x(t_1)=x(t_2)=\sigma$.

    Since $(\sigma,y(t_\ast))\in\partial\mathrm{conv}(S)$, it follows that $|x(t_\ast)-\sigma|\ge\delta$. Consequently,
    \begin{align*}
        \int_{t_1}^{t_2}|\dot{x}(t)|dt
        &\ge |x(t_1)-x(t_\ast)|+|x(t_\ast)-x(t_2)|\\
        &=2|x(t_\ast)-\sigma|\ge2\delta.
    \end{align*}
    By the Cauchy--Schwarz inequality,
    $$
        \int_{\gamma^{-1}(U)}\dot{x}(t)^2dt
        \ge\int_{t_1}^{t_2}\dot{x}(t)^2dt
        \ge\frac{4\delta^2}{t_2-t_1}
        \ge\frac{4\delta^2}{T}.
    $$
    Hence,
    $$
        E_g[\gamma]\ge E_g[\pi\circ\gamma]+\frac{2\delta^2}{T}
        \ge\inf_{\eta\in\Omega(S)}E_g[\eta]+\frac{2\delta^2}{T}.
    $$
    Taking the infimum over $\gamma\in\mathcal P_\delta$, we conclude that
    $$
        \inf_{\gamma\in\mathcal P_\delta}E_g[\gamma]
        \ge\inf_{\eta\in\Omega(S)}E_g[\eta]+\frac{2\delta^2}{T}
        >\inf_{\eta\in\Omega(S)}E_g[\eta].
    $$
    The hypotheses of Lemma \ref{lemma: obstacle_enlargement} are therefore satisfied, and hence every uniformly and weakly $H^1$ convergent subsequence of $(q_n)$ converges strongly in $H^1$ to a minimizer of $E_g$ over $\overline{\Omega(\mathrm{conv}(S))}$.
\end{example}

Finally, we provide a counterexample in which $S$ is not locally strongly Lipschitz, but nevertheless $\overline{\Omega} = \Omega_{\mathrm{wk}}$.

\begin{example}
    Consider $\R^2$ with the standard Euclidean metric, and let
    $B=\overline B_1(0)$. For each $n\in\N$, define
    $$
    p_n=(1-2^{-n},0),
    \qquad
    r_n=2^{-n-3},
    $$
    and let $H_n=B_{r_n}(p_n)$. We define the forbidden region
    $$
    S:=B\setminus\bigcup_{n\in\N}H_n.
    $$
    Thus, $S$ is obtained by removing a sequence of disjoint
    circular cavities from the closed unit ball, whose centers
    converge to $p=(1,0)\in\partial B$. A depiction of $S$ projected onto the $xy$-plane is given in Figure \ref{fig:spherical_holes}.
    \begin{figure}[h]
        \centering
        \includegraphics[width=0.6\linewidth]{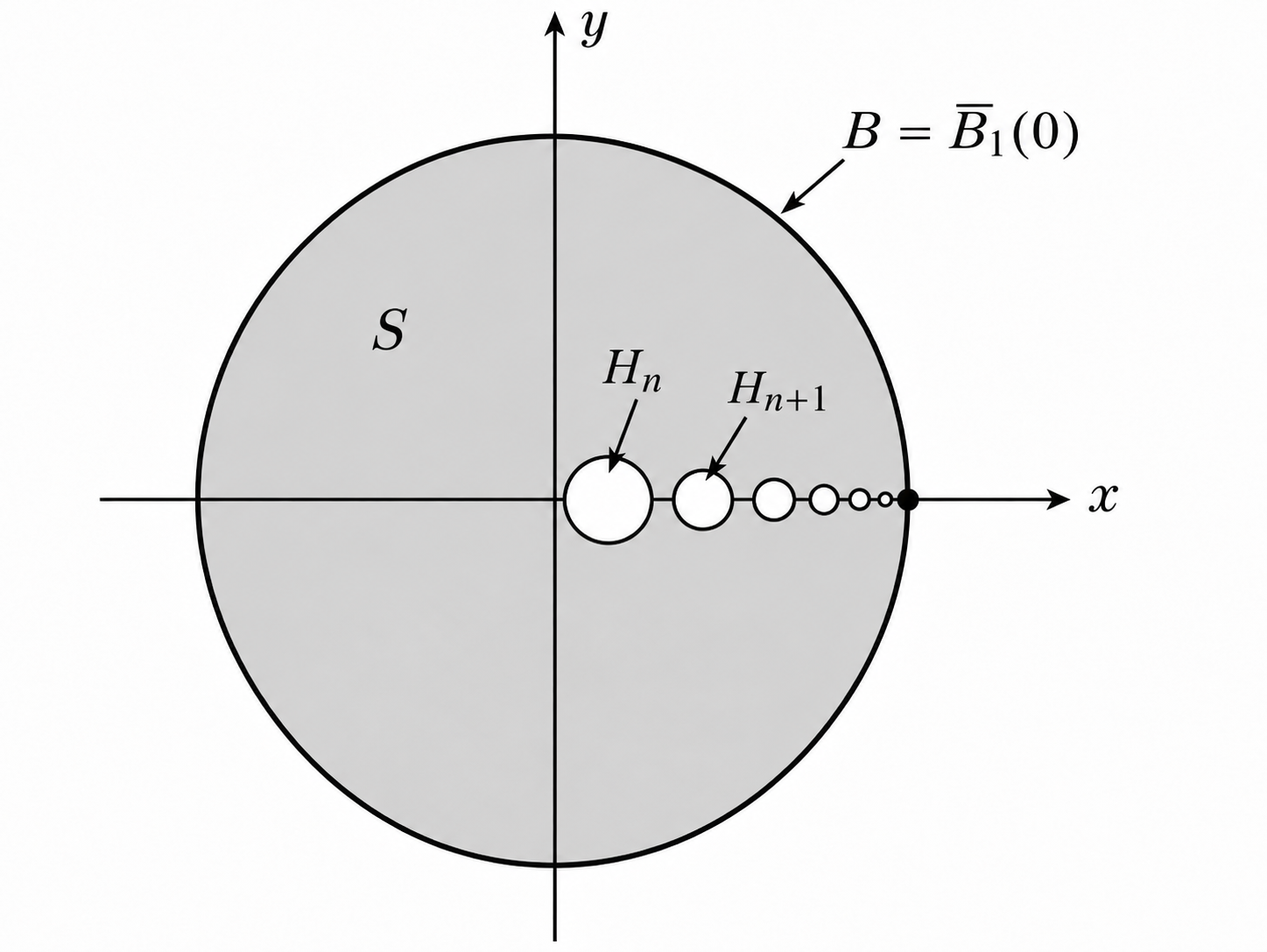}
        \caption{A qualitative depiction of the forbidden region $S$ (not to scale). The holes $H_n$ removed from the ball $B$ are pairwise disjoint, have radii $r_n \to 0$, and centers $p_n \to p$.}
        \label{fig:spherical_holes}
    \end{figure}
    Clearly, $S$ is compact. Moreover, it is connected, since
    $$
    S=\bigcap_{N\in\N}
    \left(B\setminus\bigcup_{n=1}^N H_n\right)
    $$
    is a decreasing intersection of nonempty compact connected
    sets. We also have $S=\overline{\mathrm{int}(S)}$.
    In particular, $S$ is a connected, regular closed region
    with compact boundary. Nevertheless, the exterior of $S$ fails to be locally
    connected at $p$, and hence is not locally strongly Lipschitz at $p$. Indeed,
    $$
    \R^2\setminus S
    =
    (\R^2\setminus B)\cup\bigcup_{n\in\N}H_n,
    $$
    where each $H_n$ is a distinct connected component of
    the exterior. Since the cavities accumulate at $p$,
    every neighborhood of $p$ contains points belonging to
    different connected components of $\R^2\setminus S$.

    We now show that $\overline{\Omega}=\Omega_{\mathrm{wk}}$ for any fixed endpoints $q_0,q_T$ satisfying $R_S(q_0,q_T)>0$. Observe that
    $$
        \R^2\setminus\mathrm{int}(S)
        =
        (\R^2\setminus\mathrm{int}(B))
        \cup\bigcup_{n\in\N}\overline H_n.
    $$
    For each fixed $n\in\N$, the set $\overline H_n$ is both open and closed relative to $\R^2\setminus\mathrm{int}(S)$, since it is separated by a positive distance from the remaining sets in the union. Consequently, since the image of any continuous curve is connected, every $q\in\Omega_{\mathrm{wk}}$ must satisfy either $q([0,T])\subset\R^2\setminus\mathrm{int}(B)$ or $q([0,T])\subset\overline H_n$ for some $n\in\N$.

    Suppose first that $q_0,q_T\in\R^2\setminus B$. Then every curve in $\Omega$ lies entirely outside $B$, and every curve in $\Omega_{\mathrm{wk}}$ lies in $\R^2\setminus\mathrm{int}(B)$. Therefore, with the prescribed boundary conditions,
    $\Omega(S)=\Omega(B)$ and $\Omega_{\mathrm{wk}}(S)=\Omega_{\mathrm{wk}}(B)$. Since $B$ is a closed locally strongly Lipschitz domain, it follows that
    $\overline{\Omega(S)}=\Omega_{\mathrm{wk}}(S)$.

    Otherwise, feasibility implies that $q_0,q_T\in H_n$ for some fixed $n\in\N$. In this case, every curve in $\Omega$ lies entirely in $H_n$, while every curve in $\Omega_{\mathrm{wk}}$ lies in $\overline H_n$. Hence, taking $S'=\R^2\setminus H_n$, we have
    $\Omega(S)=\Omega(S')$ and $\Omega_{\mathrm{wk}}(S)=\Omega_{\mathrm{wk}}(S')$. Since $S'$ is a closed locally strongly Lipschitz domain, we again conclude that
    $\overline{\Omega(S)}=\Omega_{\mathrm{wk}}(S)$.

    Thus, for every feasible pair of endpoints,
    $\overline{\Omega}=\Omega_{\mathrm{wk}}$. In particular, every sequence of minimizing penalty geodesics admits a strongly $H^1$ convergent subsequence, despite the failure of local strong Lipschitz regularity of $S$.
\end{example}

\subsection{Metric Inflations and Erosions of Forbidden Regions}

In many practical applications, it is not necessary to construct an exact minimizer of the optimization problem \eqref{eq: optimal control problem}. Rather, it suffices to construct a \emph{near-minimizing} curve $q\in\Omega$. Theorem \ref{thm: convergence_of_minimizers} shows that, if $(q_n)$ is a sequence of constant-speed length-minimizing geodesics with respect to $g_n=g+df_n\otimes df_n$, where $(df_n)$ is a sequence formed from a uniformly avoiding family of functions, then
$$
    \lim_{n\to\infty}E_g[q_n]
    =\inf_{\gamma\in\Omega}E_g[\gamma].
$$
Moreover, by Theorem \ref{thm: avoidance_point_obs}, we have $q_n\in\Omega$ for all sufficiently large $n$. Hence, it will often suffice to compute $q_n$ for some large $n\in\N$, even without additional regularity assumptions on $S$ or the avoidance domain $\Omega$.

On the other hand, without additional regularity assumptions on $S$, designing a uniformly avoiding family $(f_\tau)$ and subsequently computing some $q_n$ can be computationally cumbersome. Lemma \ref{lemma: obstacle_enlargement} provides a criterion under which the forbidden region $S$ can be enlarged to some $\widetilde S\supset S$ while retaining the desired minimization properties. If this enlargement has a more tractable geometric structure than the original forbidden region, then $(f_\tau)$ can alternatively be designed with respect to $\widetilde S$. In this section, we propose an alternative strategy based on \emph{metric inflations} of the forbidden region. Such a strategy is particularly useful when handling lower-dimensional forbidden regions, such as hypersurfaces, since the previous sufficient condition of closed locally strongly Lipschitz domains requires $S=\overline{\mathrm{int}(S)}$, and therefore does not apply when $\mathrm{int}(S)=\emptyset$.

For $\varepsilon>0$, define the \emph{$\varepsilon$-inflation} of $S$ by
$$
    S_\varepsilon^+:=\overline{B_\varepsilon(S)},
$$
and the corresponding \emph{$\varepsilon$-avoidance domain} by
$$\Omega_\varepsilon^+
    := \Omega_{\mathrm{wk}}(S_\varepsilon^+)
    =\{q\in X\mid q([0,T])\cap \mathrm{int}(S_\varepsilon^+)=\emptyset\}.$$
If $R_S(q_0,q_T)>0$, then $\Omega_\varepsilon^+\ne\emptyset$ for all sufficiently small $\varepsilon>0$. Moreover, since $B_\varepsilon(S) \subseteq \mathrm{int}(S_{\varepsilon}^+)$, it follows that
$$\{q \in X \ \vert \ c_S[q]> \varepsilon\} \subseteq\Omega_{\varepsilon}^+ \subseteq \{q \in X \ \vert \ c_S[q] \ge \varepsilon\} \subseteq \Omega.$$
In particular, it is easily confirmed that
$$
    \bigcup_{\varepsilon>0}\Omega_\varepsilon^+ = \Omega.
$$
Thus, a curve avoids $S$ if and only if it weakly avoids $S_\varepsilon^+$ for some $\varepsilon>0$. We first show that the avoidance domains of metric inflations of $S$ typically satisfy our principal topological condition of interest.

\begin{lemma}
    Fix $q_0,q_T\in M$ and a closed subset $S\subseteq M$. Then, $\overline{\Omega(S_\varepsilon^+)} = \Omega_\varepsilon^+$ for all but at most countably many $\varepsilon > 0$.
\end{lemma}

\begin{proof}
    We recall that the clearance function $c_S$ is continuous in the strong $H^1$ topology, and $$\overline{\Omega(S_\varepsilon^+)} = \overline{\{x \in X \ \vert \ c_S[x] > \varepsilon\}} \subseteq \Omega_\varepsilon^+ \subseteq  \{x \in X \ \vert \ c_S[x] \ge \varepsilon\}$$ for every $\varepsilon > 0$. Hence, if $q \in \Omega_\varepsilon^+ \setminus \overline{\Omega(S_\varepsilon^+)}$,
    then $c_S[q] = \varepsilon$. On the other hand, we have
    $$q \in X \setminus  \overline{\Omega(S_\varepsilon^+)} \subseteq X \setminus \Omega(S_\varepsilon^+) = \{x \in X \ \vert \ c_S[x] \le \varepsilon\},$$
    from which it follows that $c_S \le \varepsilon$ on an open neighborhood of $q$ in the strong $H^1$ topology. Therefore, $q$ is a local maximum of $c_S$. Finally, $X$ is separable and metrizable in the strong $H^1$ topology, and hence is second countable. The result follows by applying the fact that any function on a second-countable topological space has at most countably many distinct local maximum values to $c_S$. 
\end{proof}

One immediate consequence of interest is that any forbidden region $S$ can be replaced by an arbitrarily small metric inflation $S_\varepsilon^+$ such that $\Omega_{\mathrm{wk}}(S_\varepsilon^+)=\overline{\Omega(S_\varepsilon^+)}$. By Theorem \ref{thm: convergence_of_minimizers}, suitable sequences of length-minimizing geodesics of penalty metrics adapted to $S_\varepsilon^+$ then admit subsequences converging strongly in $H^1$ to a global minimizer of the corresponding minimization problem \eqref{eq: optimal control problem} (taken with respect to $S_\varepsilon^+$). Moreover,
the corresponding optimal energies satisfy
$$
    \lim_{\varepsilon\to0^+}
    \inf_{q\in\Omega(S_\varepsilon^+)}E_g[q]
    =\inf_{q\in\Omega(S)}E_g[q].
$$
Hence, these inflations can be chosen so that the limiting minimizers are feasible near-minimizers of the original avoidance problem. We now turn our attention to studying the asymptotic behavior of sequences of minimizers of the corresponding minimization problems for metric inflations of $S$.

In particular, consider the family of constrained optimization problems
$$
    \min_{q\in\Omega_\varepsilon^+}E_g[q].
$$
As before, these problems can be characterized using the extended-real functionals $F_\varepsilon^+:X\to\overline{\R}$ defined by
$$
    F_\varepsilon^+[q]:=
    \begin{cases}
        E_g[q], & q\in\Omega_\varepsilon^+,\\
        +\infty, & \text{otherwise}.
    \end{cases}
$$
The $\Gamma$-limit of these functionals is given by the following result.

\begin{theorem}[Convergence under Metric Inflation]
\label{thm: epsilon_avoidance}
\label{thm: conv_minimizers_inflation}
    Let $(M,g)$ be a complete Riemannian manifold, and let
    $q_0,q_T\in M$ and $S\subset M$ be a nonempty closed set
    satisfying $R_S(q_0,q_T)>0$. For any sequence
    $\varepsilon_n\to0^+$, define
    $F_n^+:=F_{\varepsilon_n}^+$ and
    $\Omega_n^+:=\Omega_{\varepsilon_n}^+$.
    Then
    $$
        F_n^+\overset{\Gamma}{\longrightarrow}E^\ast
    $$
    with respect to the strong $H^1$ topology.

    Moreover, for all sufficiently large $n\in\N$, the
    functional $F_n^+$ admits a global minimizer
    $q_n\in\Omega_n^+$. Choosing these minimizers with
    constant speed, we have:
    \begin{enumerate}
        \item $\displaystyle \lim_{n\to\infty}F_n^+[q_n]
            =\lim_{n\to\infty}E_g[q_n]
            =\inf_{\gamma\in\Omega}E_g[\gamma].$

        \item The sequence $(q_n)$ admits a subsequence
        $(q_{n_k})$ converging uniformly and weakly in
        $H^1$ to some $q\in\Omega_{\mathrm{wk}}$.

        \item For any such subsequence,
        $q_{n_k}\to q$ strongly in $H^1$ if and only if
        $q\in\overline\Omega$. In this case, $q$ is a
        global minimizer of $E^\ast$, and
        $\displaystyle E_g[q]=\min_{\gamma\in\overline\Omega}E_g[\gamma]= \inf_{\gamma\in\Omega}E_g[\gamma].$
    \end{enumerate}
\end{theorem}

\begin{proof}
    We first establish the $\Gamma$-liminf inequality.
    Since $\Omega_\varepsilon^+\subset\Omega
    \subset\overline\Omega$ for every $\varepsilon>0$,
    we have
    $$
        E^\ast[q]\le F_n^+[q]
    $$
    for every $q\in X$ and $n\in\N$. Let $q_n\to q$
    in the strong $H^1$ topology. Since
    $\overline\Omega$ is closed and $E_g$ is continuous
    in this topology, the functional $E^\ast$ is
    lower semicontinuous. Consequently,
    $$
        E^\ast[q]
        \le\liminf_{n\to\infty}E^\ast[q_n]
        \le\liminf_{n\to\infty}F_n^+[q_n],
    $$
    proving the $\Gamma$-liminf inequality.

    We now construct recovery sequences. Fix $q\in X$.
    If $q\notin\overline\Omega$, then $E^\ast[q]=+\infty$,
    and the constant sequence $q_n=q$ is a recovery
    sequence. Otherwise, suppose that
    $q\in\overline\Omega$. By definition of the closure,
    there exists a sequence
    $(\gamma_k)_{k\in\N}\subset\Omega$ such that
    $\gamma_k\to q$ strongly in $H^1$.
    Since $\varepsilon_n\to0^+$ and
    $c_S[\gamma_k]>0$ for each $k$, we may choose a
    strictly increasing sequence $(N_k)_{k\in\N}$
    such that
    $$
        \varepsilon_n<c_S[\gamma_k],
        \qquad \forall n\ge N_k.
    $$
    We define the indices
    $$
        k_n:=\max\{k\in\N:N_k\le n\},
        \qquad n\ge N_1,
    $$
    and take $q_n:=\gamma_{k_n}$, defining the
    finitely many preceding terms arbitrarily.
    Since $k_n\to\infty$, we have $q_n\to q$ strongly
    in $H^1$. Furthermore, $c_S[q_n]>\varepsilon_n$,
    and hence $q_n\in\Omega_n^+$ for all $n\ge N_1$.
    By continuity of the energy functional in the
    strong $H^1$ topology, it follows that
    $$
        \lim_{n\to\infty}F_n^+[q_n]
        =\lim_{n\to\infty}E_g[q_n]
        =E_g[q]=E^\ast[q].
    $$
    Thus, $(q_n)$ is a recovery sequence for $q$,
    proving that
    $F_n^+\overset{\Gamma}{\longrightarrow}E^\ast$.

    We now consider the convergence of minimizers.
    Since $R_S(q_0,q_T)>0$, the domains $\Omega_n^+$
    are nonempty for all sufficiently large $n$.
    Moreover, $\Omega_{n}^+$ consists of curves taking values in the closed subset $M\setminus \mathrm{int}(S_{\varepsilon_n}^+)$, which is boundedly compact by the Hopf--Rinow Theorem. By Corollary 2.5.20 of \cite{Burago2001}, there exists a length-minimizing curve joining $q_0$ to $q_T$ in this set, so that $F_n^+$ admits a global minimizer $q_n\in\Omega_n^+$.

    Fix any $\gamma\in\Omega$. Since
    $c_S[\gamma]>0$ and $\varepsilon_n\to0^+$,
    we have $\gamma\in\Omega_n^+$ for all
    sufficiently large $n$. Since
    $\Omega_n^+\subset\Omega$, minimality of $q_n$
    implies that
    $$
        \inf_{\eta\in\Omega}E_g[\eta]
        \le E_g[q_n]\le E_g[\gamma]
    $$
    for all sufficiently large $n$. Taking the
    limit inferior and superior, and then the
    infimum over $\gamma\in\Omega$, we conclude that
    $$
        \lim_{n\to\infty}F_n^+[q_n]
        =\lim_{n\to\infty}E_g[q_n]
        =\inf_{\gamma\in\Omega}E_g[\gamma],
    $$
    proving the first conclusion.

    In particular, $(q_n)$ has uniformly bounded
    energy, and therefore admits a subsequence
    converging weakly in $H^1$ and uniformly to
    some $q\in X$, by the same compactness argument
    used in Theorem
    \ref{thm: convergence_of_minimizers}.
    Since $q_n\in\Omega_n^+\subset\Omega$,
    uniform convergence implies that
    $q\in\Omega_{\mathrm{wk}}$, proving the
    second conclusion.

    Finally, suppose that $q\in\overline\Omega$.
    By continuity of $E_g$ in the strong $H^1$
    topology and weak lower semicontinuity,
    we obtain
    \begin{align*}
        \inf_{\gamma\in\Omega}E_g[\gamma]
        &=\inf_{\gamma\in\overline\Omega}E_g[\gamma]
        \le E_g[q] \le\liminf_{k\to\infty}E_g[q_{n_k}]
        =\inf_{\gamma\in\Omega}E_g[\gamma].
    \end{align*}
    Thus $E_g[q_{n_k}]\to E_g[q]$, and the
    weak-to-strong convergence argument used in
    Theorem \ref{thm: convergence_of_minimizers}
    gives $q_{n_k}\to q$ strongly in $H^1$.
    Moreover, $q$ minimizes $E^\ast$ over $X$.

    Conversely, if $q_{n_k}\to q$ strongly in $H^1$,
    then $q\in\overline\Omega$, since
    $q_{n_k}\in\Omega$ for every $k$.
    This proves the final conclusion.
\end{proof}

Contrasting Theorem \ref{thm: convergence_of_minimizers} with Theorem \ref{thm: conv_minimizers_inflation}, we see that one can readily swap metric inflations over a fixed forbidden region with inflations of the forbidden region with respect to a fixed background metric without compromising the underlying asymptotic behavior of minimizing sequences. Of course, obtaining a minimizing sequence of the functionals $F_n^+$ requires solving a constrained optimization problem at each step—the resolution of which was our very purpose for introducing the penalty metric strategy in the first place. A consequence, however, is that a \emph{diagonal} argument can be applied.

\begin{corollary}[Simultaneous inflation and penalization]
\label{cor: simultaneous_inflation}
    Let $(M,g)$ be a complete Riemannian manifold,
    and let $q_0,q_T\in M$ and $S\subset M$ be a
    nonempty closed set satisfying $R_S(q_0,q_T)>0$.
    For every sufficiently small $\varepsilon>0$,
    let $(f_\tau^\varepsilon)_{\tau\in\mathcal I_\varepsilon}$
    be a uniform avoidance family adapted to
    $S_\varepsilon^+$.

    Then there exists a selection
    $\tau(\varepsilon)\in\mathcal I_\varepsilon$
    such that, for any sequence $\varepsilon_n\to0^+$,
    we have
    $$
        E_n\overset{\Gamma}{\longrightarrow}E^\ast
    $$
    with respect to the strong $H^1$ topology, where
    $$
        f_n:=f_{\tau(\varepsilon_n)}^{\varepsilon_n},
        \qquad
        g_n:=g+df_n\otimes df_n,
        \qquad
        E_n:=E_{g_n}.
    $$
    Moreover, if $(q_n)$ is any sequence of
    constant-speed, length-minimizing $g_n$-geodesics
    joining $q_0$ to $q_T$, then
    $q_n\in\Omega(S_{\varepsilon_n}^+)$ for
    all sufficiently large $n$, and
    $$
        \lim_{n\to\infty}E_n[q_n]
        =\lim_{n\to\infty}E_g[q_n]
        =\inf_{\gamma\in\Omega}E_g[\gamma].
    $$
    The compactness and convergence conclusions
    of Theorem \ref{thm: convergence_of_minimizers}
    also hold.
\end{corollary}

\begin{proof}
    For each sufficiently small $\varepsilon>0$, let
    $\tau_\varepsilon(\rho)$ and $\alpha_\varepsilon(\rho)$
    denote the selection and gradient bound associated
    with the uniform avoidance family adapted to
    $S_\varepsilon^+$. By the barrier blow-up condition
    and the cofinality of $\tau_\varepsilon(\rho)$ as
    $\rho\to0^+$, we may choose
    $0<\rho(\varepsilon)<\varepsilon/2$ such that
    $\alpha_\varepsilon(\rho(\varepsilon))
        \le\varepsilon$
    and
    $$
        \inf_{\substack{z\in S_\varepsilon^+\\
        w\in M\setminus B_{\varepsilon/2}(S_\varepsilon^+)}}
        |f_{\tau_\varepsilon(\rho(\varepsilon))}^\varepsilon(z)
        -f_{\tau_\varepsilon(\rho(\varepsilon))}^\varepsilon(w)|
        \ge \frac1{\varepsilon}.
    $$
    Define
    $\tau(\varepsilon):=\tau_\varepsilon(\rho(\varepsilon))$
    and $f_\varepsilon:=f_{\tau(\varepsilon)}^\varepsilon$.
    Since
    $$
        M\setminus B_{2\varepsilon}(S)
        \subseteq
        M\setminus B_{\varepsilon/2}(S_\varepsilon^+)
        \subseteq
        M\setminus B_{\rho(\varepsilon)}(S_\varepsilon^+),
    $$
    it follows that
    $$
        \sup_{x\in M\setminus B_{2\varepsilon}(S)}
        \|\operatorname{grad}_g f_\varepsilon(x)\|_g
        \le\varepsilon,
    $$
    and
    $$
        \inf_{\substack{z\in S\\
        w\in M\setminus B_{2\varepsilon}(S)}}
        |f_\varepsilon(z)-f_\varepsilon(w)|
        \ge\frac1{\varepsilon}.
    $$

    We claim that $(f_\varepsilon)_{\varepsilon>0}$
    is a uniform avoidance family adapted to $S$,
    where the index set is directed by decreasing
    $\varepsilon$. Indeed, for any fixed $r>0$,
    the preceding estimates give
    $$
        \sup_{x\in M\setminus B_r(S)}
        \|\operatorname{grad}_g f_\varepsilon(x)\|_g
        \le\varepsilon,
    $$
    and
    $$
        \inf_{\substack{z\in S\\
        w\in M\setminus B_r(S)}}
        |f_\varepsilon(z)-f_\varepsilon(w)|
        \ge\frac1{\varepsilon}
    $$
    whenever $2\varepsilon<r$.
    Thus, both the bounded-gradient and barrier
    blow-up conditions are satisfied. Moreover,
    choosing $\varepsilon(r)<r/2$ with
    $\varepsilon(r)\to0^+$ and taking
    $\alpha(r):=\varepsilon(r)$ verifies the
    uniform condition \eqref{eq: uniform_avoidance}. Consequently, for any sequence
    $\varepsilon_n\to0^+$, Theorem \ref{thm: Gamma_convergence} and
    Theorem \ref{thm: convergence_of_minimizers}
    imply that
    $$E_n\overset{\Gamma}{\longrightarrow}E^\ast,$$
    together with the stated convergence of optimal
    energies and the compactness and convergence
    properties of minimizing geodesics.

    It remains only to show that the minimizing
    geodesics eventually avoid the inflated regions.
    Fix any $\gamma\in\Omega$. Since
    $c_S[\gamma]>0$, we have
    $$
        c_{S_\varepsilon^+}[\gamma]
        \ge c_S[\gamma]-\varepsilon
        >\frac{\varepsilon}{2}
    $$
    for all sufficiently small $\varepsilon>0$.
    Moreover, by construction,
    $$
        \sup_{x\in M\setminus B_{\varepsilon/2}(S_\varepsilon^+)}
        \|\operatorname{grad}_g f_\varepsilon(x)\|_g
        \le\varepsilon,
    $$
    while
    $$
        \inf_{\substack{z\in S_\varepsilon^+\\
        w\in M\setminus B_{\varepsilon/2}(S_\varepsilon^+)}}
        |f_\varepsilon(z)-f_\varepsilon(w)|
        \ge\frac1{\varepsilon}.
    $$
    Since $1/\varepsilon\to+\infty$, the
    hypotheses of Theorem \ref{thm: avoidance_point_obs}
    are satisfied for all sufficiently small
    $\varepsilon>0$, with the forbidden region
    $S_\varepsilon^+$, clearance radius
    $r=\varepsilon/2$, and reference path $\gamma$.
    Hence every length-minimizing geodesic of
    $g+df_\varepsilon\otimes df_\varepsilon$
    connecting $q_0$ to $q_T$ avoids
    $S_\varepsilon^+$ for all sufficiently small
    $\varepsilon>0$. In particular,
    $q_n\in\Omega(S_{\varepsilon_n}^+)$
    for all sufficiently large $n$.
\end{proof}

Complementary to metric inflations, one can consider metric \emph{erosions} of the forbidden region. For $\varepsilon>0$, define the \emph{$\varepsilon$-erosion} of $S$ by
$$
    S_\varepsilon^-:=M\setminus B_\varepsilon(M\setminus S)
    =\{x\in S\mid d_g(x,M\setminus S)\ge\varepsilon\}.
$$
One immediate consequence is that $S_\varepsilon^-=\emptyset$ for every $\varepsilon>0$ whenever $\mathrm{int}(S)=\emptyset$. Thus, unlike inflation, erosion eliminates lower-dimensional information and need not recover the original avoidance problem. Below, we show that the types of topological obstructions preventing $\overline{\Omega} = \Omega_{\mathrm{wk}}$ are destroyed under arbitrarily small metric erosions of the forbidden region. 

Define the corresponding weak-avoidance domains by
$$
    \Omega_\varepsilon^-
    :=\Omega_{\mathrm{wk}}(S_\varepsilon^-)
    =\{q\in X\mid q([0,T])\cap\mathrm{int}(S_\varepsilon^-)=\emptyset\},
$$
and the associated extended-real functionals $F_\varepsilon^-:X\to\overline\R$ by
$$
    F_\varepsilon^-[q]:=
    \begin{cases}
        E_g[q], & q\in\Omega_\varepsilon^-,\\
        +\infty, & \text{otherwise}.
    \end{cases}
$$
Since $S_\varepsilon^-\subset\mathrm{int}(S)$ for every $\varepsilon>0$, we have $\Omega_{\mathrm{wk}}\subseteq\Omega_\varepsilon^-$. Together with the inclusions established above, this yields
$$
    \Omega_\varepsilon^+\subseteq\Omega\subseteq\overline\Omega
    \subseteq\Omega_{\mathrm{wk}}\subseteq\Omega_\varepsilon^-.
$$
We also define the weak-avoidance functional $E_{\mathrm{wk}}^\ast:X\to\overline\R$ by
$$
    E_{\mathrm{wk}}^\ast[q]:=
    \begin{cases}
        E_g[q], & q\in\Omega_{\mathrm{wk}},\\
        +\infty, & \text{otherwise}.
    \end{cases}
$$
The $\Gamma$-limit under erosion admits the following characterization.

\begin{theorem}[Variational Limit under Metric Erosion]\label{thm: erosion_gamma_limit}
    Let $(M,g)$ be a complete Riemannian manifold, and let $q_0,q_T\in M$ and $S\subset M$ be a nonempty closed set satisfying $R_S(q_0,q_T)>0$. For any sequence $\varepsilon_n\to0^+$, define $F_n^-:=F_{\varepsilon_n}^-$ and $\Omega_n^- := \Omega_{\varepsilon_n}^-$. Then
    $$F_n^-\overset{\Gamma}{\longrightarrow}E_{\mathrm{wk}}^\ast$$
    with respect to the strong $H^1$ topology. In particular,
    $$F_n^-\overset{\Gamma}{\longrightarrow}E^\ast
        \quad\Longleftrightarrow\quad
        \overline\Omega=\Omega_{\mathrm{wk}}.$$
    Moreover, $F_n^-$ admits a global minimizer $q_n$ for each $n \in \N$, and every such sequence admits a subsequence $(q_{n_k})_{k \in \N}$ which converges strongly in $H^1$ to some $q \in \Omega_{\mathrm{wk}}$ satisfying
    $$\lim_{k \to \infty} F_{n_k}^-[q_{n_k}] = E_g[q] = \min_{\gamma \in \Omega_{\mathrm{wk}}} E_g[\gamma].$$
\end{theorem}

\begin{proof}
    We first establish the $\Gamma$-liminf inequality. Fix $q\in X$ and let $q_n\to q$ strongly in $H^1$. If $q\in\Omega_{\mathrm{wk}}$, then $E_{\mathrm{wk}}^\ast[q]=E_g[q]$, and continuity of $E_g$ in the strong $H^1$ topology, together with $E_g\le F_n^-$, yields
    $$
        E_{\mathrm{wk}}^\ast[q]
        =\lim_{n\to\infty}E_g[q_n]
        \le\liminf_{n\to\infty}F_n^-[q_n].
    $$
    Otherwise, suppose that $q\notin\Omega_{\mathrm{wk}}$. Then there exists $t_0\in[0,T]$ such that $q(t_0)\in\mathrm{int}(S)$. In particular,
    $$
        \delta:=d_g(q(t_0),M\setminus S)>0.
    $$
    Since strong $H^1$ convergence implies uniform convergence, and $\varepsilon_n\to0^+$, we have
    $$
        d_g(q_n(t_0),M\setminus S)>\varepsilon_n
    $$
    for all sufficiently large $n$. Hence $q_n(t_0)\in\mathrm{int}(S_{\varepsilon_n}^-)$, so that $q_n\notin\Omega_{n}^-$ for all sufficiently large $n$. Therefore,
    $$
        \liminf_{n\to\infty}F_n^-[q_n]
        =+\infty=E_{\mathrm{wk}}^\ast[q],
    $$
    proving the $\Gamma$-liminf inequality.

    We now construct recovery sequences. Fix $q\in X$. If $q\notin\Omega_{\mathrm{wk}}$, then $E_{\mathrm{wk}}^\ast[q]=+\infty$, and the constant sequence $q_n=q$ is a recovery sequence. Otherwise, $q\in\Omega_{\mathrm{wk}}\subseteq\Omega_{n}^-$ for every $n$, so the constant sequence $q_n=q$ satisfies
    $$
        F_n^-[q_n]=E_g[q]=E_{\mathrm{wk}}^\ast[q].
    $$
    Thus $F_n^-\overset{\Gamma}{\longrightarrow}E_{\mathrm{wk}}^\ast$.

    If $\overline\Omega=\Omega_{\mathrm{wk}}$, then $E_{\mathrm{wk}}^\ast=E^\ast$, giving the stated convergence. Conversely, suppose that $\overline\Omega\ne\Omega_{\mathrm{wk}}$. Since $\overline\Omega\subseteq\Omega_{\mathrm{wk}}$, there exists $q\in\Omega_{\mathrm{wk}}\setminus\overline\Omega$. The constant sequence $q_n=q$ satisfies
    $$
        \liminf_{n\to\infty}F_n^-[q_n]
        =E_g[q]<+\infty=E^\ast[q],
    $$
    so that the $\Gamma$-liminf inequality for $E^\ast$ fails. This proves the equivalence.

    Finally, since $\Omega\subseteq\Omega_{\mathrm{wk}}
    \subseteq\Omega_n^-$ for every $n\in\N$, the domains
    $\Omega_n^-$ are nonempty. Moreover, $\Omega_n^-$ is
    the weak avoidance domain of the closed subset
    $S_{\varepsilon_n}^-$, so that $F_n^-$ admits a global
    minimizer $q_n\in\Omega_n^-$ by the same argument
    used in Theorem \ref{thm: epsilon_avoidance}.
    
    Fix any $\gamma\in\Omega$. Since
    $\gamma\in\Omega_n^-$ for every $n\in\N$,
    minimality of $q_n$ implies that
    $$
        E_g[q_n]=F_n^-[q_n]\le E_g[\gamma].
    $$
    Thus, $(q_n)$ has uniformly bounded energy, and
    therefore admits a subsequence $(q_{n_k})$
    converging uniformly and weakly in $H^1$ to some
    $q\in X$, by the same compactness argument used
    in Theorem \ref{thm: convergence_of_minimizers}.
    Since $q_{n_k}\in\Omega_{n_k}^-$, we have
    $$
        \max_{t\in[0,T]}
        d_g(q_{n_k}(t),M\setminus S)
        \le\varepsilon_{n_k}.
    $$
    By uniform convergence and $\varepsilon_{n_k}\to0^+$,
    it follows that
    $$
        \max_{t\in[0,T]}d_g(q(t),M\setminus S)=0,
    $$
    so that $q\in\Omega_{\mathrm{wk}}$. In particular, $q\in\Omega_{n_k}^-$ for every
    $k\in\N$, and hence minimality of $q_{n_k}$
    implies that
    $$
        E_g[q_{n_k}]=F_{n_k}^-[q_{n_k}]
        \le F_{n_k}^-[q]=E_g[q].
    $$
    Together with weak lower semicontinuity of $E_g$,
    this gives
    $$
        E_g[q]
        \le\liminf_{k\to\infty}E_g[q_{n_k}]
        \le\limsup_{k\to\infty}E_g[q_{n_k}]
        \le E_g[q].
    $$
    Thus $E_g[q_{n_k}]\to E_g[q]$, and so (combined with weak $H^1$ convergence), $q_{n_k}\to q$ strongly in $H^1$. Finally, for any $\gamma\in\Omega_{\mathrm{wk}}$,
    we have $\gamma\in\Omega_{n_k}^-$ for every
    $k\in\N$. Therefore,
    $$
        E_g[q_{n_k}]\le E_g[\gamma].
    $$
    Taking the limit as $k\to\infty$, we conclude that
    $$
        E_g[q]
        =\min_{\gamma\in\Omega_{\mathrm{wk}}}E_g[\gamma]
        =\lim_{k\to\infty}F_{n_k}^-[q_{n_k}],
    $$
    completing the proof.

\end{proof}

Thus, inflation and erosion yield the respective variational limits $E^\ast$ and $E_{\mathrm{wk}}^\ast$, which coincide precisely when $\overline\Omega=\Omega_{\mathrm{wk}}$.

\section{Conclusions and Future Work}
In this paper, we have studied the realization of geodesic confinement (\textbf{OB1}) and the approximation of state-constrained length minimization (\textbf{OB2}) through Riemannian penalty metrics of the form $g_f=g+df\otimes df$. We have obtained quantitative sufficient conditions guaranteeing that the corresponding length-minimizing geodesics connecting given boundary data avoid a prescribed forbidden region $S$. In particular, whenever the avoidance problem is feasible, this can be achieved by a smooth, finite penalty metric without imposing regularity conditions on the forbidden region. We have also established uniform confinement results for families of boundary conditions, including noncompact families, under suitable geometric and topological assumptions.

In the study of variational limits of penalty metrics, we have shown that the energies associated with uniformly avoiding penalty families $\Gamma$-converge to the relaxation $E^\ast$ of the original energy restricted to avoiding curves in the strong $H^1$ topology. The corresponding minimizing geodesics recover the optimal constrained energy, and admit subsequences converging uniformly and weakly in $H^1$. Such limits are always contained in the weak avoidance domain $\Omega_{\mathrm{wk}}$, and strong $H^1$ convergence is governed by whether the limiting curve belongs to $\overline{\Omega}$. We have identified geometric conditions ensuring $\overline{\Omega}=\Omega_{\mathrm{wk}}$, while counterexamples show that these conditions are not necessary. Finally, we have established that inflations of the forbidden region lead to the same variational limit $E^\ast$, and can be combined with the penalty metric strategy to produce a hybrid strategy in which both the metrics and the forbidden regions vary at each step. On the other hand, metric erosions of the forbidden region results in the weak-avoidance functional $E_{\mathrm{wk}}^\ast$ as the variational limit. As such, the $\Gamma$-limits of metric inflations and erosions coincide precisely when $\overline{\Omega}=\Omega_{\mathrm{wk}}$.

Several questions remain open. Practically, it is desirable to obtain quantitative error estimates relating the magnitude and spatial concentration of the penalties to the convergence of minimizing energies and trajectories. Such estimates would inform the numerical construction of penalty functions and the choice of penalty parameters in computational implementations, as stiffness of the geodesic spray is likely to impose numerical difficulties. A second direction is to identify geometric or topological conditions, beyond the locally strongly Lipschitz setting, which characterize when strictly avoiding curves are dense among weakly avoiding curves. Finally, we are interested in studying further geometric and topological properties of the variational limits of penalty metrics, such as the pointed Gromov--Hausdorff convergence of the corresponding metric spaces $(M, d_{g_\tau})$, or suitable convergence of the Laplace--Beltrami operators associated to penalty metrics.

\appendix

\section{Finite-Energy Paths on Riemannian Manifolds}
\label{app: Sobolev_paths}

Let $(M,g)$ be a complete Riemannian manifold. Fix $T>0$ and
$p\in M$, and consider the space $L_g^2([0,T],T_pM)$ of
square-integrable curves taking values in $T_pM$, equipped
with the inner product
\[
    \langle v,w\rangle_{L_g^2}
    :=
    \int_0^T g_p(v(t),w(t))\,dt.
\]
Since $g_p$ is positive-definite, the induced norm is
equivalent to the standard $L^2$ norm, and hence
$L_g^2([0,T],T_pM)$ is a Hilbert space. Every $v\in L_g^2([0,T],T_pM)$ determines a unique
absolutely continuous curve $q:[0,T]\to M$ satisfying
\[
    \dot q(t)=\mathcal P^q_{0,t}v(t),
    \qquad q(0)=p,
\]
almost everywhere, where $\mathcal P^q_{s,t}$ denotes
Levi--Civita parallel translation along $q$ from $q(s)$
to $q(t)$. This construction is known as
\emph{Cartan development}. Conversely, every absolutely
continuous curve $q$ starting at $p$ with finite
Riemannian energy determines an element
$v\in L_g^2([0,T],T_pM)$ through
\[
    v(t)=\mathcal P^q_{t,0}\dot q(t).
\]
Since parallel translation is an isometry, we have
\[
    E_g[q]
    =
    \frac{1}{2}\int_0^T\|\dot q(t)\|_g^2\,dt
    =
    \frac{1}{2}\|v\|_{L_g^2}^2.
\]

We therefore define the Sobolev path space
$H_p^1([0,T],M)$ as the collection of curves obtained
through Cartan development. Equivalently,
\[
    H_p^1([0,T],M)
    =
    \left\{
        q\in AC([0,T],M)
        \ \middle|\
        q(0)=p,\ E_g[q]<+\infty
    \right\}.
\]
In particular, development and parallel translation
provide a bijective identification
\[
    H_p^1([0,T],M)
    \cong
    L_g^2([0,T],T_pM).
\]
We equip $H_p^1([0,T],M)$ with the strong and weak
topologies induced by this identification. In particular,
writing $v_q(t):=\mathcal P^q_{t,0}\dot q(t)$, we have
\[
    q_n\to q \text{ strongly in }H_p^1
    \quad\Longleftrightarrow\quad
    v_{q_n}\to v_q \text{ strongly in }L_g^2,
\]
and likewise for weak convergence.

It follows that any sequence
$(q_n)\subset H_p^1([0,T],M)$ with uniformly bounded
Riemannian energies admits a weakly convergent
subsequence, since $L_g^2$ is reflexive. Moreover,
since weak convergence together with convergence of norms
implies strong convergence in a Hilbert space, we conclude
that
\[
        q_n\rightharpoonup q
        \quad\text{and}\quad
        E_g[q_n]\to E_g[q]
        \quad\Longrightarrow\quad
        q_n\to q \text{ strongly in }H_p^1.
\]

The strong $H^1$ topology obtained through this construction
agrees with the usual Sobolev topology defined using
local coordinates or embeddings into Euclidean space.
The corresponding sequential weak convergence is likewise
compatible with the conventional weak Sobolev formulation
and implies uniform convergence on $[0,T]$. For a
classical formulation of Cartan development,
see \cite{Kobayashi1957}. 
Finally, we define the full Sobolev path space by
\[
    H^1([0,T],M)
    :=
    \bigsqcup_{p\in M}H_p^1([0,T],M).
\]
The initial-point projection $q\mapsto q(0)$ gives
$H^1([0,T],M)$ the structure of a smooth Hilbert
fiber bundle over $M$. Its topology is induced by
the fiberwise Cartan development identification with
the Hilbert vector bundle
\[
    \bigsqcup_{p\in M}L_g^2([0,T],T_pM)
    \longrightarrow M,
\]
and agrees with the standard strong Sobolev topology \cite{Eells-Elworthy}.

\bibliographystyle{amsplain}
\bibliography{references}

\end{document}